\pdfoutput=1
\documentclass{amsart}
\usepackage{colortbl} 
\newcommand{\rowrule}{\arrayrulecolor{black!25}\midrule\arrayrulecolor{black}}
\usepackage{quiver}
\usepackage[mathscr]{eucal}
\usepackage{amssymb}
\usepackage[dvipsnames]{xcolor} 
\usepackage[normalem]{ulem}
\usepackage{wasysym}
\usepackage{amsthm}
\usepackage{bbold}
\usepackage{comment}
\usepackage{enumitem}
\usepackage{amsmath}
\usepackage{tikz-cd}
\usetikzlibrary{cd}
\usepackage{stmaryrd} 
\usepackage{etoolbox} 
\usepackage{microtype}
\usepackage{booktabs,array}
\newcolumntype{L}[1]{>{\raggedright\arraybackslash}p{#1}}
\usepackage{adjustbox}
\usepackage{ mathdots }
\usepackage{bbm}
\usepackage{mathtools}
\usetikzlibrary{decorations.pathmorphing} 

\usepackage{tcolorbox}

\usepackage{comment}
\excludecomment{strongfiltrations}

\usepackage[unicode]{hyperref} 

\definecolor{dark-red}{rgb}{0.5,0.15,0.15}
\definecolor{dark-blue}{rgb}{0.15,0.15,0.6}
\definecolor{dark-green}{rgb}{0.15,0.6,0.15}

\hypersetup{
    colorlinks, linkcolor=OliveGreen,
    citecolor=OliveGreen, urlcolor=OliveGreen
}

\usepackage[nameinlink,capitalise,noabbrev]{cleveref}

\numberwithin{equation}{section}
\usepackage[all]{xy}
\xyoption{line}
\usepackage{graphicx}
\usepackage{caption}

\newtheorem{thmx}{Theorem}

\newtheorem{Thm}[equation]{Theorem}
\newtheorem*{Thm*}{Theorem}
\newtheorem*{MainThm*}{Main Theorem}
\newtheorem{Prop}[equation]{Proposition}
\newtheorem{Lem}[equation]{Lemma}
\newtheorem{Cor}[equation]{Corollary}

\newtheorem*{Que*}{Question}

\theoremstyle{remark}
\newtheorem{Def}[equation]{Definition}

\newtheorem{Not}[equation]{Notation}
\newtheorem{Exa}[equation]{Example}

\newtheorem{Cons}[equation]{Construction}

\newtheorem{Hyp}[equation]{Hypothesis}
\newtheorem{Rec}[equation]{Recollection}

\newtheorem{Rem}[equation]{Remark}
\newtheorem{Que}[equation]{Question}

\tikzset{
    labelrotatebelow/.style={anchor=north, rotate=90, inner sep=1.0mm}
}
\tikzset{
    labelrotateabove/.style={anchor=south, rotate=90, inner sep=1.0mm}
}
\SelectTips{cm}{10}

\newcommand{\nc}{\newcommand}
\nc{\dmo}{\DeclareMathOperator}
\renewcommand{\emptyset}{\varnothing}

\usepackage[disable]{todonotes}

\nc{\overbar}[1]{\mkern 1.5mu\overline{\mkern-1.5mu#1\mkern-1.5mu}\mkern 1.5mu}

\nc{\kappaaux}{g}
\nc{\kappaCh}{{\kappaaux(\cat C_h)}}
\nc{\kappam}{{\kappaaux({\mathfrak m})}}
\nc{\kappaP}{\Gamma_{\cat P}\unit}
\nc{\kappaQ}{{\kappaaux(\cat Q)}}
\nc{\kappaCP}{{\kappaaux_{\cat C}(\cat P)}}
\nc{\kappaDP}{{\kappaaux_{\cat D}(\cat P)}}
\nc{\kappaCQ}{{\kappaaux_{\cat C}(\cat Q)}}
\nc{\kappaDQ}{{\kappaaux_{\cat D}(\cat Q)}}
\nc{\kappaphiB}{{\kappaaux(\phi(\cat B))}}
\nc{\kappaphiQ}{{\kappaaux(\varphi(\cat Q))}}

\dmo{\Sub}{Sub}
\dmo{\Proj}{Proj}
\dmo{\LMod}{LMod}
\dmo{\cell}{cell}
\nc{\Prst}{{\cat P}\mathrm{r^{st}}}
\nc{\Mack}[2]{\mathrm{Mack}_{#1}(#2)}
\dmo{\fin}{{fin}}
\dmo{\Sphere}{\mathbb{S}}
\dmo{\Alg}{Alg}
\dmo{\CAlg}{CAlg}
\nc{\HA}{{\rmH \hspace{-0.2em}\bbA}}
\nc{\HZ}{{\rmH \hspace{-0.2em}\bbZ}}
\nc{\HZbar}{{\rmH \hspace{-0.2em}\underline{\bbZ}}}
\nc{\Fp}{{\bbF_{\hspace{-0.1em}p}}}
\nc{\HFp}{{\rmH \hspace{-0.15em}\bbF_{\hspace{-0.1em}p}}}

\nc{\mathfrakp}{\mathfrak{p}}
\nc{\mathfrakq}{\mathfrak{q}}
\nc{\mathfrakS}{\mathfrak{S}}
\nc{\mathfrakT}{\mathfrak{T}}
\nc{\Z}{\mathbb{Z}}
\nc{\cF}{\mathcal{F}}
\nc{\hspec}[1]{\Spc^\mathrm{h}({#1})}

\dmo{\Id}{Id}
\dmo{\Loc}{Loc}
\dmo{\Spc}{Spc}
\nc{\Ideals}{{\cat L}\mathrm{oc}_{\otimes}}
\nc{\fIdeals}{{\cat L}\mathrm{oc}_{\otimes}^{\fin}}
\nc{\tIdeals}{{\cat T}\mathrm{hick}_{\otimes}}
\nc{\thickid}{\mathrm{thickid}}
\nc{\thick}[1]{\mathrm{thick}\langle #1 \rangle}
\nc{\thickt}[1]{\mathrm{thick}_\otimes\langle #1 \rangle}
\nc{\loct}[1]{\mathrm{Loc}_\otimes\langle #1 \rangle}
\dmo{\End}{End}
\dmo{\Mor}{Mor}
\dmo{\Hom}{Hom}
\dmo{\id}{id}
\dmo{\im}{im}
\dmo{\Ker}{Ker}
\dmo{\coker}{coker}
\dmo{\ind}{ind}
\dmo{\Ind}{Ind}
\dmo{\CoInd}{coind}
\dmo{\res}{res}
\dmo{\infl}{infl}
\dmo{\triv}{triv}
\dmo{\Tel}{Tel} 
\dmo{\grMod}{grMod}%
\dmo{\Mod}{Mod}%
\dmo{\opname}{op}
\dmo{\SH}{\mathcal{S}\mathcal{H}}
\dmo{\smallb}{b}
\dmo{\Spec}{Spec}
\dmo{\supp}{supp}
\dmo{\Supp}{Supp}
\dmo{\cosupp}{cosupp}
\dmo{\Cosupp}{Cosupp}
\dmo{\hsupp}{hsupp}
\dmo{\esupp}{esupp}
\dmo{\qsupp}{qsupp}
\dmo{\eqsupp}{eqsupp}
\dmo{\Pinj}{Pinj}
\dmo{\Inj}{Inj}

\dmo{\Wide}{Wide}
\nc{\bbL}{\mathbb{L}}
\nc{\bbA}{\mathbb{A}}
\nc{\bbE}{\mathbb{E}}
\nc{\bbN}{\mathbb{N}}
\nc{\bbQ}{\mathbb{Q}}
\nc{\bbZ}{\mathbb{Z}}
\nc{\bbF}{\mathbb{F}}
\nc{\bbS}{\mathbb{S}}
\nc{\cat}[1]{\mathscr{#1}}

\nc{\cA}{\mathcal{A}}
\nc{\cB}{\mathcal{B}}
\nc{\cC}{\mathcal{C}}
\nc{\cD}{\mathcal{D}}
\nc{\cE}{\mathcal{E}}
\nc{\cU}{\mathcal{U}}

\nc{\CB}{\mathbf{B}}

\nc{\sD}{\mathsf{D}}

\nc{\ihom}{{\underline{\hom}}}
\nc{\iHom}{\mathcal{H}\mathrm{om}}

\nc{\Mid}{\,\big|\,}
\nc{\SET}[2]{\big\{\,#1\Mid#2\,\big\}}
\nc{\unit}{\mathbb{1}}
\nc{\xra}{\xrightarrow}

\dmo{\Sp}{Sp}
\dmo{\Ho}{Ho}
\dmo{\Fin}{Fin}
\dmo{\add}{add}
\dmo{\Fun}{Fun}
\dmo{\Ext}{Ext}

\dmo{\Map}{Map}
\dmo{\Span}{Span}
\dmo{\N}{N}
\dmo{\Cat}{Cat}
\dmo{\colim}{colim}
\dmo{\hocolim}{hocolim}
\dmo{\Ch}{Ch}
\dmo{\Gr}{Gr}
\nc{\CA}{\cat A}
\nc{\CU}{\cat U}

\dmo{\Ab}{Ab}
\dmo{\Set}{Set}
\dmo{\ev}{ev}
\dmo{\Spcl}{Spcl}
\nc{\Funadd}{\Fun_{\add}}
\dmo{\proj}{proj}
\dmo{\cof}{cof}
\dmo{\deftensor}{Def^\otimes}
\dmo{\defcoid}{Def^{coid}}

\dmo{\dual}{dual}

\dmo{\Perf}{Perf}
\dmo{\tel}{tel}

\dmo{\rk}{rk}

\dmo{\FIdl}{\mathrm{Thick}_\otimes^{\mathrm{fg}}}
\dmo{\Idl}{\mathrm{Thick}_\otimes}
\dmo{\PIdl}{Spec}
\dmo{\Fd}{Fd}
\nc{\hatS}{\widehat{\mathcal{S}}}
\nc{\CS}{\mathcal{S}}
\dmo{\LS}{LS}
\nc{\hatLS}{\widehat{\mathrm{LS}}}

\dmo{\glo}{glo}
\dmo{\Pic}{Pic}
\dmo{\gl}{gl}
\nc{\fan}[1]{\mathscr{F}_{#1}}
\dmo{\GL}{GL}
\dmo{\fib}{fib}
\dmo{\Out}{Out}
\dmo{\Fan}{Fan}
\dmo{\cons}{cons}
\dmo{\Cov}{Cov}

\renewcommand{\leq}{\leqslant}
\renewcommand{\geq}{\geqslant}

\nc{\ua}{\mathord{\uparrow}}
\nc{\da}{\mathord{\downarrow}}

\newcommand{\sfD}{\mathsf{D}}

\DeclareMathOperator{\op}{op}
\DeclareMathOperator{\inv}{inv}

\newcommand{\A}[1]{\mathsf{A}(#1)} 
\newcommand{\D}[1]{\mathsf{D}(#1)} 

\newcommand{\bbm}       {\left[\begin{matrix}}
\newcommand{\ebm}       {\end{matrix}\right]}
\newcommand{\bsm}       {\left[\begin{smallmatrix}}
\newcommand{\esm}       {\end{smallmatrix}\right]}

\makeatletter
\newcommand{\smallbullet}{} 
\DeclareRobustCommand\smallbullet{%
  \mathord{\mathpalette\smallbullet@{0.7}}%
}
\newcommand{\smallbullet@}[2]{%
  \vcenter{\hbox{\scalebox{#2}{$\m@th#1\bullet$}}}%
}
\makeatother
\makeatletter
\newcommand{\largebullet}{} 
\DeclareRobustCommand\largebullet{%
  \mathord{\mathpalette\largebullet@{1.5}}%
}
\newcommand{\largebullet@}[2]{%
  \vcenter{\hbox{\scalebox{#2}{$\m@th#1\bullet$}}}%
}

\newcommand{\Cprime}{\cat C^{\mathrm{pr}}}
\DeclareMathOperator{\tors}{tors}
\DeclareMathOperator{\gen}{gen}
\newcommand{\Char}{\chi}
\dmo{\nt}{nt}

\makeatother

\newcounter{enum-resume-hack}
\Crefname{Thm}{Theorem}{Theorems}
\Crefname{Prop}{Proposition}{Propositions}
\Crefname{Lem}{Lemma}{Lemmas}
\Crefname{thmx}{Theorem}{Theorems}
\Crefname{Idea}{Idea}{Ideas}
\Crefname{Def}{Definition}{Definitions}
\Crefname{Rem}{Remark}{Remarks}
\Crefname{Cor}{Corollary}{Corollaries}

 \AddToHook{env/Thm/begin}{     \crefalias{equation}{Thm}}
\AddToHook{env/Exa/begin}{     \crefalias{equation}{Exa}}
\AddToHook{env/Prop/begin}{    \crefalias{equation}{Prop}}
\AddToHook{env/Lem/begin}{     \crefalias{equation}{Lem}}
\AddToHook{env/Cor/begin}{     \crefalias{equation}{Cor}}
\AddToHook{env/Conj/begin}{    \crefalias{equation}{Conj}}
\AddToHook{env/Rem/begin}{    \crefalias{equation}{Rem}}
\AddToHook{env/Def/begin}{    \crefalias{equation}{Def}}
\AddToHook{env/Idea/begin}{    \crefalias{equation}{Idea}}

\begin{document}

\title[Ideals in global representation theory]{Global representation theory: \\
\smaller{} Structural phenomena of localizing ideals}

 \author[Barrero]{Miguel Barrero}
 \author[Barthel]{Tobias Barthel}
 \author[Heard]{Drew Heard}
 \author[Pol]{Luca Pol}
 \author[Williamson]{Jordan Williamson}

\date{\today}

\makeatletter
\patchcmd{\@setaddresses}{\indent}{\noindent}{}{}
\patchcmd{\@setaddresses}{\indent}{\noindent}{}{}
\patchcmd{\@setaddresses}{\indent}{\noindent}{}{}
\patchcmd{\@setaddresses}{\indent}{\noindent}{}{}
\patchcmd{\@setaddresses}{\indent}{\noindent}{}{}
\makeatother

\address{Miguel Barrero, Department of Mathematics, University of Aberdeen, Fraser Noble Building}
\email{miguel.barrero@abdn.ac.uk}
\urladdr{https://sites.google.com/view/mbarrero}

\address{Tobias Barthel, Max Planck Institute for Mathematics, Vivatsgasse 7, 53111 Bonn, Germany}
\email{tbarthel@mpim-bonn.mpg.de}
\urladdr{https://sites.google.com/view/tobiasbarthel/}

\address{Drew Heard, Department of Mathematical Sciences, Norwegian University of Science and Technology, Trondheim}
 \email{drew.k.heard@ntnu.no}
\urladdr{https://folk.ntnu.no/drewkh/}

\address{Luca Pol, Max Planck Institute for Mathematics, Vivatsgasse 7, 53111 Bonn, Germany}
\email{pol@mpim-bonn.mpg.de}
\urladdr{https://sites.google.com/view/lucapol/}

\address{Jordan Williamson, Department of Algebra, Faculty of Mathematics and Physics, Charles University in Prague, Sokolovsk\'{a} 83, 186 75 Praha, Czech Republic}
\email{williamson@karlin.mff.cuni.cz}
 \urladdr{https://jordanwilliamson1.github.io/}

\begin{abstract}
    We study localizing ideals in global representation theory, with the aim of illustrating the exotic behavior that appears in non-rigid tt-geometry. For example in this setting, one needs to differentiate between the notions of smashing and $\otimes$-smashing ideals. Our main contribution is a classification of localizing, smashing, and $\otimes$-smashing ideals in global representation theory for some special families of finite groups, such as cyclic $p$-groups. We also verify that a generalized version of the telescope conjecture holds for many interesting families of finite groups. 
\end{abstract}


\maketitle

\vspace{-0.5cm}
\setcounter{tocdepth}{1}
\tableofcontents

\vspace{-0.5cm}
\section{Introduction}
\subsection*{Localizing ideals in rigid tt-categories}
Consider a rigidly-compactly generated tt-category $\cat T$, in short, a big tt-category. One way to describe its geometry is by classifying its localizing ideals $\cat L \subseteq \cat T$. This is in general an intractable problem. However, in favourable cases, a complete classification can be achieved via the theory of \emph{stratification} \cite{BarthelHeardSers2023Stratification,BIK}. For instance, \cite{BarthelHeardSers2023Stratification} provides conditions for when a classification of localizing ideals of $\cat T$ can be obtained via a support function which takes values in arbitrary subsets of a topological space $\Spc(\cat T^c)$, the Balmer spectrum of $\cat T^c$ as introduced in \cite{Balmer2005}. A curious feature of stratification is that although the parameterizing object is a topological space, the topology plays no role in the classification of localizing ideals. This makes the problem of classifying localizing ideals in some cases easier than the analogous classification problem for thick ideals.
One can go one step further and classify prominent classes of ideals $\cat L \subseteq \cat T$, for example:
\begin{itemize}
    \item \emph{finite}:  $\cat L$ is generated by a set of compact objects of $\cat T$;
    \item \emph{smashing}: the localization functor $L\colon \cat T \to \cat T$ associated to $\cat L$ preserves small coproducts. 
\end{itemize}
It is well-known that any finite ideal is smashing, and the converse implication is the content of the telescope conjecture for $\cat T$. As a degenerate situation, one can investigate how complicated a big tt-category can be when all localizing ideals are finite. The following result establishes strong constraints in terms of its spectrum, see \cref{cor:all_finite_has_finite_discrete_spectrum}.

\begin{thmx}\label{thmA}
    Let $\cat T$ be a rigidly-compactly generated tt-category. If all the localizing ideals of $\cat{T}$ are finite, then its spectrum $\Spc(\cat{T}^c)$ is finite discrete. 
\end{thmx}

The goal of this paper is to highlight how the study of ideals changes when we leave the world of rigid tt-categories.

\subsection*{New phenomena in the non-rigid setting}
Now consider a compactly generated tt-category $\cat T$ such that the compact objects $\cat T^c$ form an essentially small tt-category. This assumption implies that any dualizable object is compact in $\cat T$, but the converse implication does not hold in general. In this setting we find that:
\begin{enumerate}
     \item There is an example of non-rigid tt-category $\cat T$ for which the localizing ideals are classified in terms of its Balmer spectrum $\Spc(\cat T^c)$ \emph{together} with its topology, see \cref{thm:pcyclic_ideals}.
     \item There are new types of localizing ideals: in addition to the usual notions of finite and smashing ideals, there is the new notion of $\otimes$-\emph{smashing} ideals $\cat L \subseteq \cat T$ where we require that the canonical map $\kappa_t\colon L\unit \otimes t \to Lt$ is an isomorphism for all $t \in \cat T$, where $L$ denotes the localization functor associated to $\cat{L}$. The notions of smashing and $\otimes$-smashing ideals agree in the rigid setting, but they can be genuinely different otherwise, see for example \cref{prop:osmashingideals_hsupp}.
    \item There is an example of a non-rigid tt-category where all localizing ideals are finite but whose Balmer spectrum is neither finite nor discrete, see \cref{cor:pcyclic_finiteideals} and \cref{thm:cyclicp-spectrum}.  This shows that \cref{thmA} fails outside the rigid setting. 
\end{enumerate}
Examples of non-rigid tt-categories exhibiting these phenomena arise naturally in representation theory, see \cite{PolStrickland2022,BBPSWstructural}.

\subsection*{Global representation theory}
Global representation theory studies compatible collections of representations of the outer automorphism groups in a specific family $\cat U$ of finite groups. Global representations are organized into an abelian category 
\[
\A{\cat U}=\Fun(\cat U^{\op},\Mod(k)),
\]
where $k$ is a field of characteristic zero. The category $\A{\cat U}$ is symmetric monoidal with the pointwise tensor product, and its derived category $\D{\cat U}$ is a compactly generated tt-category that is seldom rigidly-compactly generated (see \cref{prop-rigid}). However, under mild assumptions on $\cat U$ (\cref{hyp2}) which we will always assume throughout, the subcategory of compact objects $\D{\cat U}^c$ forms a tt-category, see \cref{prop-compact-gen-DU}. There is a natural notion of \emph{homological support} for objects $X \in \D{\cat U}$ via the formula
\[
\hsupp(X)=\{G \in \pi_0 \cat U \mid H_*(X(G))\not =0\}.
\]
In the previous paper \cite{BBPSW2025bpp}, the authors studied to what extent this notion of support captures the tt-geometry of ``small'' (derived) global representations. In this paper we go one step further and provide a tt-classification of all (derived) global representations for various families, see \cref{sec-first-example,sec-linear}.
\begin{thmx}\label{thmB}
Consider the following families $\cat U$ of finite groups:
\begin{enumerate}
    \item $\cat F$ is an essentially finite family (i.e., $\pi_0 \cat F$ is finite);
    \item $\Cprime$ the family of cyclic groups of prime order together with the trivial group;
    \item $\cat C_p$ the family of cyclic $p$-groups for a prime number $p$;
    \item $\cat E_p$ the family of elementary abelian $p$-groups for a prime number $p$.
\end{enumerate}
The (extended) homological support induces the following classification of ideals in $\D{\cat U}$:
\begin{center}
\upshape
\renewcommand{\arraystretch}{1.25}
\begin{tabular}{@{}l L{2.4cm} L{2.4cm} L{2.7cm} L{2.6cm}@{}}
\toprule
    family & finite & smashing & $\otimes$-smashing & localizing \\ \midrule
    $\cat{F}$ & subsets of $\pi_0\cat{F}$ & subsets of $\pi_0\cat{F}$ & upwards closed subsets of $\pi_0\cat{F}$ & subsets of $\pi_0\cat{F}$ \\ \rowrule
    $\Cprime$ & opens of $\pi_0\widehat{\Cprime}$ & opens of $\pi_0\widehat{\Cprime}$ & upwards closed subsets of $\pi_0\Cprime$ & subsets of $\pi_0\Cprime$ \\ \rowrule
    $\cat{C}_p$ & opens of $\pi_0\cat{C}_p^+$ & opens of $\pi_0\cat{C}_p^+$ & upwards closed opens of $\pi_0\cat{C}_p^+$ & opens of $\pi_0\cat{C}_p^{+}$ \\ \rowrule
    $\cat{E}_p$ & cofinite or empty subsets of $\pi_0\cat{E}_p$ & cofinite or empty subsets of  $\pi_0\cat{E}_p$ & upwards closed subsets of $\pi_0\cat{E}_p$ & partial classification \\
\bottomrule
\end{tabular}
\end{center}
Here, we used the following notation:
\begin{itemize}
    \item $\pi_0\cat U^+$ denotes the one-point compactification of the discrete set $\pi_0\cat U$,
    \item $\pi_0\widehat{\Cprime}$ is the set $\pi_0\Cprime$ topologised as the one-point compactification of the discrete set $\pi_0\Cprime\setminus\{1\}$ with $1$ as the added point,
   \item a subset $S \subseteq \pi_0\cat U$ is \emph{upwards closed} if $G \in S$ and $H \twoheadrightarrow G$ imply $H \in S$. 
\end{itemize}
\end{thmx}
If $\cat F$ is an essentially finite family which is not a groupoid, then the derived category $\D{\cat F}$ is a non-rigid tt-category, and the above classification shows that in this case the notions of smashing and $\otimes$-smashing ideals are different. Similarly, the derived category $\D{\cat C_p}$ gives an example of a non-rigid tt-category where all localizing ideals are finite, but the Balmer spectrum $\pi_0 \cat C_p^+$ is neither finite nor discrete, thus showing that \cref{thmA} fails outside of the rigidly-compactly generated setting. Moreover, for this family, the localizing ideals are classified by the open subsets of $\pi_0 \cat C_p^+$. This contrasts with the setting of \cite{BarthelHeardSers2023Stratification}, where the classification of localizing ideals is obtained via \emph{arbitrary} subsets of the spectrum. Finally, we observe that the classification of localizing ideals for the family of elementary abelian $p$-groups can be broken down into two separate problems: the classification of torsion localizing ideals and that of non-torsion localizing ideals. While the former appears to be currently out of reach, we obtain a complete classification of the latter (see \cref{thm:pea_ideals}). 

In the non-rigid setting, for instance in global representation theory, one can easily verify that any finite ideal is necessarily smashing. In this setting, we may thus ask whether a generalized version of the Telescope Conjecture holds: Are smashing ideals automatically finite? Our classification (\cref{thmB}) implies: 

\begin{thmx}
    Let $\cat U$ be any of the families in \cref{thmB}. The Telescope Conjecture holds for $\D{\cat U}$.
\end{thmx}

In future work, we hope to revisit the question in which generality the telescope conjecture holds for global representations of families of finite groups. 

\subsection*{Related work}
The classification of finite, smashing and localizing ideals for essentially finite families has already appeared in the literature, although not precisely in our setting, see for instance \cite{Sabatini}. We also point out work of Peng Xu \cite{PengXu} where the author independently studies a classification of smashing and localizing ideals in $\D{\cat U}$ for the same families considered in this paper. The author reduces the classification problem to the abelian level, whereas our approach is to work entirely in the derived category and apply tt-geometric techniques. For all these families, however, our classification of $\otimes$-smashing ideals is new and, to the best of our knowledge, has not appeared elsewhere in the literature.

\subsection*{Conventions and terminology}
    \begin{enumerate}
        \item Throughout this paper, we will assume that our big tt-categories $\cat{T}$ are compactly generated. 
        \item We will write $\cat{T}^c$ for the full subcategory of compact objects and $\cat{T}^d$ for the full subcategory of dualisable objects.
        \item We will additionally assume that the compact objects $\cat T^c$ are closed under tensor products in $\cat T$, and that the unit object $\unit \in \cat T^c$ is compact.
        \item We will often abbreviate \emph{localizing ideal} to \emph{ideal}.
        \item We write $\tIdeals(\cat{T}^c)$ for the lattice of thick ideals of $\cat{T}^c$ and $\Ideals(\cat{T})$ for the collection of localizing ideals of $\cat{T}$.
    \end{enumerate}

\subsection*{AI Declaration}
The results of this paper were worked out approximately by February 2026. In particular, no AI was used in the process of producing this paper, for either mathematical, expository, or editorial purposes, with only one exception: \cref{rem:pea_torsion} relies on work with LLMs, but the results mentioned there are not included in this paper.

\subsection*{Acknowledgements}
This paper is an outgrowth of a larger project joint with Neil Strickland and we thank him for many fruitful conversations on global representation theory. MB, TB, DH, and LP are grateful to Max Planck Institute for Mathematics in Bonn for its hospitality and financial support. MB, TB, and LP were supported by the European Research Council (ERC) under Horizon Europe (grant No.~101042990). JW is supported by the project PRIMUS/23/SCI/006 from Charles University and the Charles University Research Centre program No.~UNCE/24/SCI/022. This research was supported through the program ``Oberwolfach Research Fellows" by the Mathematisches Forschungsinstitut Oberwolfach in 2025.

\section{Localizing ideals and localizations}\label{sec:general-behaviour}
In this section, we introduce the  finite, smashing and $\otimes$-smashing ideals of a tt-category, and relate these notions, with a focus on the non-rigidly compactly generated setting. In the final part we characterize when the Balmer spectrum of a tt-category is finite discrete in terms of finiteness properties of its stalks, see \cref{prop-stalk-criterion}.

\subsection{Finite, smashing and $\otimes$-smashing ideals}
Throughout this section, $\cat T$ denotes a compactly generated triangulated category equipped with a symmetric monoidal structure whose tensor product is exact and preserves small coproducts in each variable. We additionally assume the following:
\begin{Hyp}\label{hyp:compacts-are-tt}
    The full subcategory of compact objects $\cat{T}^c$ is a tt-subcategory of $\cat T$, i.e., the tensor unit $\unit$ of $\cat{T}$ is compact and the tensor product on $\cat T$ restricts to $\cat T^c$.
\end{Hyp}
\begin{Rem}
    The assumption that $\unit \in \cat T^c$ implies that all dualizable objects are compact, i.e., $\cat T^d \subseteq \cat T^c$. Compactly generated tt-categories for which $\cat T^d = \cat T^c$ are called rigidly-compactly generated. We will not assume this unless otherwise stated. 
\end{Rem}

We first set some notation and terminology.
\begin{Def}
    For any collection of objects $\cat S \subseteq \cat T$, the right orthogonal is defined by
    \[
        \cat S^{\perp} \coloneqq \{t \in \cat T\mid \Hom_{
    \cat T}(s,\Sigma^i t) = 0 \text{ for all } i \in \bbZ \text{ and } s \in \cat S \} \subseteq \cat T.
    \]
    Similarly, we can define the left orthogonal ${}^{\perp}\cat S$ to $\cat S$. 
\end{Def}
\begin{Def}
    Let $\cat L$ be a localizing ideal of $\cat T$. The objects in the right orthogonal $\cat L^{\perp}$ are said to be \emph{$\cat L$-local}. We say that $\cat L$ is a \emph{strictly localizing ideal} if the Verdier quotient $\cat T \to \cat T/\cat L$ has a right adjoint, in which case we write $L \colon \cat T \to \cat T$ for the associated endofunctor. 
\end{Def}
\begin{Rem}\label{rem:set_generated_localization}
    Any set-generated localizing ideal is a strictly localizing ideal, see e.g., \cite[Proposition 5.2.1 and Theorem 7.2.1]{Krause10}. 
\end{Rem}
For the following, see \cite[Theorem 2.6]{BalmerFavi2011Generalized}.
\begin{Thm}\label{thm:localization_equivalence}
    Let $\cat L$ be a strictly localizing ideal. Then the composite $\cat L^{\perp} \to \cat T \to \cat T/\cat L$ is an equivalence, and identifies $\cat L^{\perp}$ with the essential image of the localization $L$. Moreover, the inclusion $\cat{L} \to \cat{T}$ has a right adjoint $\Gamma$, giving rise to a localization triangle \[\Gamma t \to t \to Lt\] for all $t \in \cat{T}$.
\end{Thm}

\begin{Rem}
    We recall, for example from \cite[Lemma 3.3.1]{HPSaxiomatic}, that associated to any strictly localizing ideal $\cat L$ there exists a canonical comparison map $\kappa_t \colon L \unit \otimes t \to Lt$ which is an isomorphism for all dualizable objects $t \in \cat T$. 
\end{Rem}

We are now in a position to define the three types of localizing ideal of interest:
\begin{Def}\label{def:smashing_and_finite}\leavevmode
\begin{enumerate}
    \item A localizing ideal $\cat L$ of $\cat{T}$ is \emph{finite} if $\cat L$ is generated as a localizing ideal by a set of compact objects in $\cat T$. We write $\fIdeals(\cat T)$ for the collection of finite ideals in $\cat T$.
    \item A strictly localizing ideal $\cat{L}$ is \emph{smashing} if the associated endofunctor $L$ preserves small coproducts.
    \item A strictly localizing ideal $\cat L$ is called \emph{$\otimes$-smashing} if $\kappa_t\colon L\unit \otimes t \to Lt$ is an isomorphism for all $t \in \cat T$.    
\end{enumerate}
\end{Def}
We now turn to relating these notions. First we compare the notions of smashing ideals and finite ideals.

\begin{Lem}\label{lem:smashing_locals}
    A strictly localizing ideal $\cat L$ is smashing if and only if $\cat L^{\perp}$ is closed under coproducts in $\cat T$. In this case, $\cat L^{\perp}$ is a localizing subcategory of $\cat T$. 
\end{Lem}
\begin{proof}
    The first statement is a consequence of \cite[Proposition 5.5.1]{Krause10}, while the second follows immediately. 
\end{proof}
 
\begin{Prop}\label{prop:finiteidealssmashing}
    Every finite ideal is smashing.
\end{Prop}
\begin{proof}
    Suppose that $\cat{L}$ is finite, so that we may write $\cat L=\loct{\cat A}$ with $\cat A\subseteq\cat T^c$ a set. This is a strictly localizing ideal by \cref{rem:set_generated_localization} and is generated as a localizing subcategory by the compact objects
    $\cat B = \{a \otimes g \mid a \in \cat A, g \in \cat G\}$ for $\cat G$ a set of compact generators of $\cat T$. Thus $\cat L^\perp = \cat B^\perp$. Since $\cat B \subseteq \cat{T}^c$, its right orthogonal $\cat B^\perp$ is closed under coproducts, and \cref{lem:smashing_locals} applies.
\end{proof}

The converse need not hold for a given $\cat{T}$, and is the content of the telescope conjecture:
\begin{Def}\label{def:telescopeconjecture}
    We say that $\cat T$ satisfies the \emph{telescope conjecture} if every smashing ideal in $\cat T$ is finite.
\end{Def}
The following tensor version of the Neeman--Thomason theorem \cite[Theorem 2.1]{Neemanlocalization} can be found in \cite[Theorem 7.1]{Greenlees2019}.

\begin{Prop}\label{prop:idealNeemanThomason}
    If $\cat A \subseteq \cat T^c$ is a set of compact objects, then $\loct{\cat A} \cap \cat T^c= \thickt{\cat A}$ and $\Loc \langle \thickt{\cat A}\rangle = \loct{\cat A}$.
\end{Prop}

\begin{Cor}\label{cor:finiteideals}
    The assignments $\Loc\langle-\rangle$ and $(-) \cap \cat T^c$ induce mutually inverse bijections
        \[
            \tIdeals(\cat T^c) \coloneqq \{\text{thick ideals in } \cat T^c\} \overset{\cong}{\longleftrightarrow} \fIdeals(\cat T).
        \]
\end{Cor}
\begin{proof}
    This is immediate from \cref{prop:idealNeemanThomason}.
\end{proof}

We now turn to the relation between smashing and $\otimes$-smashing ideals. The following is shown in \cite[Theorem 2.13]{BalmerFavi2011Generalized}; they assume that $\cat T$ is rigidly-compactly generated, but that is not needed for the proof. 
\begin{Lem}
    \label{lem:tensorsmashingideals}
    For a strictly localizing ideal $\cat L$, the following conditions are equivalent:
    \begin{enumerate}
        \item $\cat L$ is $\otimes$-smashing;
        \item $\cat L^\perp$ is a localizing ideal of $\cat T$;
        \item tensoring the localization triangle of $\unit$ with $t$
        gives the localization triangle of $t$, naturally in $t$.
    \end{enumerate}
    Moreover, each condition implies that $\cat L$ is smashing.
\end{Lem}
\begin{Lem}\label{lem:rigidtensorsmashing}
    If $\cat T$ is rigidly-compactly generated, then every smashing ideal is $\otimes$-smashing.
\end{Lem}
\begin{proof}
    This is standard (see e.g., \cite[Lemma 3.3.1]{HPSaxiomatic}):
    the comparison map $\kappa_t\colon L\unit \otimes t \to Lt$ is an isomorphism whenever $t$ is dualizable. Since $\cat L$ is smashing, both
    $L\unit\otimes-$ and $L$ are exact and preserve coproducts. Hence the full subcategory of objects $t$ for which $\kappa_t$ is an isomorphism is a localizing subcategory of $\cat T$. By our assumption on $\cat T$, this subcategory contains all compact objects, and therefore equals $\cat T$.
\end{proof}
We can summarize the various conditions on a localizing ideal $\cat L$ as follows. Here the solid arrows hold under our standing assumptions (\cref{hyp:compacts-are-tt}), and the dashed arrows hold under the indicated additional hypothesis. 
\[
\begin{tikzcd}[column sep=large, row sep=large]
    \text{$\cat L$ is finite}
        \arrow[dr, Rightarrow]
    & &
    \text{$\cat L$ is $\otimes$-smashing}
        \arrow[dl, Rightarrow]
    \\
    & \text{$\cat L$ is smashing}
        \arrow[ul, rightarrow, dashed, bend left=35,
            "\text{\shortstack{$\cat T$ satisfies the\\telescope conjecture}}"]
        \arrow[ur, rightarrow, dashed, bend right=35,
            "\text{\shortstack{$\cat T$ is rigidly-compactly \\generated}}"',{pos=0.7}]
    &
\end{tikzcd}
\]

\subsection{Finiteness of stalk categories}

Finally, we work with the additional assumption that $\cat T$ is rigidly-compactly generated. We consider the spectrum $\Spc(\cat T^c)$ as introduced in \cite{Balmer2005}, and characterize when this is finite discrete in terms of some finiteness conditions on the stalk tt-categories. From this, we deduce that for rigidly-compactly generated tt-categories, finiteness of all localizing ideals forces the spectrum to be finite discrete. In contrast, we will see in our examples later that may fail outside the rigidly-compactly generated setting. 
\begin{Rec}\label{rem:stalk-category}
    Let $\cat T$ be rigidly-compactly generated. For $\cat P\in\Spc(\cat T^c)$, write
    \[
        \cat T_{\cat P}\coloneqq \cat T/\Loc\langle\cat P\rangle.
    \]
    We refer to $\cat T_{\cat P}$ as the stalk of $\cat T$ at $\cat P$.
    Since $\cat P$ is a thick $\otimes$-ideal of $\cat T^c$, \cref{prop:idealNeemanThomason} gives $\Loc\langle\cat P\rangle=\loct{\cat P}$; in particular the kernel of the Verdier quotient $\cat{T} \to \cat{T}_\cat{P}$ is a finite ideal, hence smashing by \cref{prop:finiteidealssmashing} and $\otimes$-smashing by \cref{lem:rigidtensorsmashing}.  We have a diagram 
    \begin{equation}\label{eq-localization}
    \begin{tikzcd}
        \cat T_{\cat P}\arrow[r, hook, "i_{\cat P}"', yshift=-1mm] &\arrow[l, "q_{\cat P}"', yshift=1mm]\cat T \arrow[r, <-, yshift=1mm, hookleftarrow] \arrow[r, yshift=-1mm] & \Loc\langle\cat P\rangle .
    \end{tikzcd}
    \end{equation}
    We write $L_{\cat P}=i_{\cat P} \circ q_{\cat P}$ for the associated localization functor and $\Gamma_{\cat P} t \to t \to L_{\cat P} t$ for the localization triangle of an object $t \in \cat T$. 
    We collect the following observations:
    \begin{enumerate}
        \item The right orthogonal $\Loc\langle\cat P\rangle^\perp$ can be identified with $\cat T_{\cat P}$, see \cref{thm:localization_equivalence}. In particular, $i_{\cat P}$ is fully faithful.
        \item The quotient functor $q_{\cat P} \colon \cat T \to \cat T_{\cat P}$ preserves compact objects, see \cite[Lemma 2.4]{Neemanlocalization}.
    \item The stalk category $\cat T_{\cat P}$ is compactly generated.
    \end{enumerate}
\end{Rec}

\begin{Prop}\label{prop-stalk-criterion}
    For $\cat T$ a rigidly-compactly generated tt-category, the following statements are equivalent:
    \begin{enumerate}
        \item for all primes $\cat P$ in $\cat T^c$, the stalk $\cat T_{\cat P}\subseteq\cat T$ is a finite localizing ideal in the sense of \cref{def:smashing_and_finite}(a);
        \item the spectrum $\Spc(\cat T^c)$ is finite discrete.
    \end{enumerate}
\end{Prop}
\begin{proof}
    First assume $(a)$ and fix $\cat P\in\Spc(\cat T^c)$. Consider the diagram \eqref{eq-localization} and put $f\coloneqq L_{\cat P}\unit=i_{\cat P}q_{\cat P}\unit \in \cat T$. By \cref{rem:stalk-category}(b) we know that $q_{\cat P}\unit $ is compact in $\cat T_{\cat P}$. We claim that $f=i_{\cat P}q_{\cat P}\unit$ is compact in $\cat T$. Indeed, by $(a)$ and \cref{prop:idealNeemanThomason}, the stalk is generated as a localizing subcategory by objects compact in $\cat T$. By \cite[Lemma 2.2]{Neemanlocalization}, the inclusion $i_{\cat P}$ gives the identification
    \[
        \cat T_{\cat P}^c=\cat T_{\cat P}\cap\cat T^c,
    \]
    from which the claim follows.

    We now claim that $\supp(f)=\gen(\cat P)$ where $\gen(\cat P) \coloneqq \{\cat Q \in \Spc(\cat T^c) \mid \cat P \subseteq \cat Q\}$ denotes the generalization closure of $\cat P$. Consider the localization triangle
    \[
        e\longrightarrow\unit\longrightarrow f\longrightarrow\Sigma e
    \]
    where $e \coloneqq \Gamma_{\cat{P}}\unit$.
    Since $\unit$ and $f$ are compact, so is $e$, and \cref{prop:idealNeemanThomason} gives $e\in\loct{\cat P}\cap\cat T^c=\cat P$. 
    
    If $\cat P\subseteq\cat Q$, then $e\in\cat Q$, so $f\notin\cat Q$ by the triangle and the properness of $\cat Q$. Therefore $\supp(f) \supseteq \gen(\cat{P})$. Conversely, if $\cat{Q} \in \supp(f)$ (i.e., $f\notin\cat Q$), then for every $x\in\cat P$ we have $x\otimes f\cong L_{\cat P}x=0 \in \cat{Q}$, using that $\Loc\langle\cat P\rangle$ is $\otimes$-smashing. Since $\cat{Q}$ is prime, this implies that $x\in\cat Q$. Thus
    \[
        \supp(f)=\{\cat Q\in\Spc(\cat T^c)\mid\cat P\subseteq\cat Q\}
        =\gen(\cat P)
    \]
    as claimed.
    
    Since $f$ is compact, $\gen(\cat P)$ is therefore Thomason.
    Ranging over all primes and passing to the Hochster dual, we see that $X\coloneqq\Spc(\cat T^c)_{\inv}$ has the property that $\overline{\{x\}}$ is open for all $x\in X$. Since every closed subset is the union of the closures of its points, every closed subset of $X$ is also open. Equivalently, every open subset is closed. Since $X$ is $T_0$, complements of open subsets separate distinct points, so $X$ is Hausdorff and hence $T_1$. Every singleton is therefore closed and thus also open. Writing $X$ as the union of its singletons, quasi-compactness implies that $X$ is finite discrete. Consequently, its Hochster dual $\Spc(\cat T^c)=X_{\inv}$ is also finite discrete. This completes the proof of $(a) \Rightarrow (b)$.

    Conversely, suppose that $\Spc(\cat T^c)$ is finite discrete. Then $\cat T$ decomposes as a product of its stalks (see for example \cite[Theorem D]{ABCSS2025pp})
    \[
        \cat T\simeq
        \prod_{\cat P\in\Spc(\cat T^c)}\cat T_{\cat P}.
    \]
    Since the product is finite, an object of $\cat T$ is compact if and only if each component is compact in its factor, so
    \[
        \cat T_{\cat P}^c=\cat T_{\cat P}\cap\cat T^c.
    \]
    Each $\cat T_{\cat P}$ is compactly generated by \cref{rem:stalk-category}, so it is generated by objects which are compact in $\cat T$, i.e., it is a finite ideal. This proves $(b) \Rightarrow (a)$.
\end{proof}

We record the following immediate consequence:

\begin{Cor}\label{cor:all_finite_has_finite_discrete_spectrum}
    Let $\cat T$ be a rigidly-compactly generated tt-category. If all the localizing ideals of $\cat{T}$ are finite, then its spectrum $\Spc(\cat{T}^c)$ is finite discrete. \qed
\end{Cor}

\begin{Rem}
    The converse to this corollary fails. Let $R$ be the ring considered by Neeman in \cite{Neeman2000Oddball}. Then $\Spc(\D{R}^c)\cong\Spec(R)$ consists of a single point. Consequently, $\D{R}^c$ has exactly two thick tensor ideals, namely $\{0\}$ and $\D{R}^c$.  Therefore by \cref{cor:finiteideals}, $\D{R}$ has exactly two finite ideals, namely $\{0\}$ and $\D{R}$. On the other hand, Neeman shows that $\D{R}$ has uncountably many Bousfield classes, each of which determines a localizing ideal. Thus not every localizing ideal of $\D{R}$ is finite.
\end{Rem}

\section{Preliminaries on global representation theory}
In this section we introduce the category of (derived) global representations and recall its key features. We refer the reader to \cite{PolStrickland2022, BBPSWstructural, BBPSW2025bpp} for further details.
\begin{Def}
  Let $\cat G$ denote the category of finite groups and conjugacy classes of surjective group homomorphisms. Let $\cat{U}\subseteq\cat{G}$ be a replete full subcategory. We say that $\cat U$ is:
 \begin{enumerate}
    \item \emph{closed downwards}: if $G \in \cat U$ and there exists a surjective group homomorphism $G \twoheadrightarrow H$, then $H \in \cat U$ too. 
    \item \emph{closed upwards}: if $H \in \cat U$ and there exists a surjective group homomorphism $G \twoheadrightarrow H$, then $G \in \cat U$ too. 
    \item a \emph{groupoid}: if every surjective homomorphism between groups in $\cat{U}$ is an isomorphism.
    \item \emph{widely closed}: if, whenever we have a pair of surjective homomorphisms $H_0\xleftarrow{}G\xrightarrow{}H_1$ with $G,H_0,H_1\in\cat{U}$, the image of the combined morphism $G\to H_0\times H_1$ is also in $\cat{U}$.  
    \item \emph{multiplicative}: if $G, H \in \cat U$ then $G \times H \in \cat U$.
    \item a \emph{global family}: if it is closed downwards and closed under subgroups.
 \end{enumerate}
 
\end{Def}

\begin{Rem}
 Wide closure is a mild condition, which follows from any number of other natural conditions that one might assume. For example, any one of the conditions (a), (b), (c), and (f) implies that $\cat{U}$ is widely closed, see \cite[Remark 3.2]{PolStrickland2022}.
\end{Rem}
\begin{Def}\label{def:up-down}
    For $G,H \in \cat U$ write $H \gg G$ if there is a surjective homomorphism $H \twoheadrightarrow G$, i.e., if $\Hom_{\cat U}(H,G) \neq \varnothing$. Since the groups are finite, $\gg$ is a partial order on $\pi_0\cat U$, where $\pi_0\cat U$ denotes the set of isomorphism classes of objects of $\cat{U}$. For $S \subseteq \pi_0\cat U$ set
    \[
        \ua S \coloneqq \SET{H \in \pi_0\cat U}{H \gg G \text{ for some } G \in S},
\]
and
\[
        \da S \coloneqq \SET{H \in \pi_0\cat U}{G \gg H \text{ for some } G \in S}.
    \]
    A subset $S$ is \emph{closed upwards in $\cat U$} if $\ua S = S$, and \emph{closed downwards in $\cat U$} if $\da S = S$. If $S$ is closed upwards in $\cat U$ then its complement is closed downwards in $\cat U$. We identify subsets of $\pi_0\cat U$ with replete full subcategories of $\cat U$; for example, $\cat F_G \coloneqq \pi_0\cat U \setminus \ua\{G\}$ is the subcategory of groups in $\cat U$ that do not surject onto $G$. 
\end{Def}
\begin{Def}
  Fix a field $k$ of characteristic 0. Let $\cat U \subseteq \cat G$ denote a subcategory of $\cat G$, assumed to be widely closed, full and replete; we refer to such a $\cat U$ simply as a \emph{family}.
    Let
    \[
       \A{\cat U} \coloneqq \Fun(\cat U^{\op},\Mod(k))
    \]
    denote the abelian category of $\cat U$-global representations, and
    \[
      \D{\cat U} \coloneqq \D{\A{\cat U}} 
    \]
    denote its derived category. The pointwise tensor product of $\A{\cat{U}}$ descends to a tensor product on $\D{\cat{U}}$, making $\D{\cat{U}}$ into a tensor triangulated category.
\end{Def}
\begin{Exa}
    Let $\cat U = \{ G \}$ denote the replete full subcategory spanned by a single
    finite group $G$. Then
    \[
      \A{\{G\}} = \Fun(\{G\}^{\op}, \Mod(k))
    \]
    is equivalent to the category of $k[\Out(G)]$-modules \cite[Example 1.7]{BBPSW2025bpp}. Hence
    \[
      \D{\{ G \}} = \D{\A{\{G\}}}
        \simeq \D{k[\Out(G)]}.
    \]
\end{Exa}

\begin{Cons}\label{con-change-of-families}
Given any functor $f\colon \cat{U} \to \cat{V}$, there is a symmetric monoidal, exact restriction functor $f^*\colon \A{\cat{V}} \to \A{\cat{U}}$ defined by $(f^*X)(G) = X(f(G))$. This admits a left adjoint $f_!$ and a right adjoint $f_*$ given by the left and right Kan extensions, respectively. These induce an adjoint triple
\begin{equation}\label{eq-change-of-families}
    \begin{tikzcd}[column sep=2cm]
        \D{\cat{V}} \ar[r, "f^*" description] & \D{\cat{U}}. \ar[l, yshift=2mm, "f_!"'] \ar[l, yshift=-2mm, "f_*"]
    \end{tikzcd}
    \end{equation}
We note that although we do not reflect it in the notation, $f_!$ and $f_*$ generally do need to be derived.  
\end{Cons}

\begin{Lem}\label{lem-change-families}
    Let $i\colon \cat{U} \hookrightarrow \cat{V}$ be the inclusion of a downwards closed family, and $j\colon \cat{V}\setminus\cat{U} \hookrightarrow \cat{V}$ be the inclusion of its upwards closed complement. Then the change of family functors \eqref{eq-change-of-families} satisfy:
\begin{enumerate}
    \item $i^*$ preserves compact objects;
    \item $i_*$ is extension by zero (i.e., for $G \in \cat{V}\setminus\cat{U}$, $(i_*X)(G)=0$), so $i_*$ commutes with tensor products;
    \item $j_!$ is extension by zero so $j_!$ commutes with tensor products;
    \item for any $X \in \D{\cat{V}}$ there is a fibre sequence $j_!j^*X \to X \to i_*i^*X$.
    \item the functors $i_*, i^*, j_!,j^*$ and $j_*$ fit into a recollement:
     \[
    \begin{tikzcd}[column sep=1.5cm]
        \D{\cat U} \arrow[r, "i_*" description] & \D{\cat V} \arrow[r, "j^*" description] \arrow[l, yshift=-2.5mm, "i^{\dagger}"] \arrow[l, yshift=2.5mm, "i^*"'] & \D {\cat V \,\backslash\, \cat{U}}\arrow[l, yshift=2.5mm, "j_!"'] \arrow[l, yshift=-2.5mm, "j_*"]
    \end{tikzcd}
    \]
\end{enumerate}
\end{Lem}
\begin{proof}
 For (a), (b) and (c) see \cite[Proposition 2.14]{BBPSW2025bpp}. For (d) and (e) see \cite[Theorem 2.17]{BBPSW2025bpp}.
\end{proof}

As a special case of \cref{con-change-of-families} we have the following:
\begin{Def}\label{def-eg-tg}
    Given $G \in \cat U$, the evaluation functor 
    \[
    \ev_G \colon \A{\cat U} \to \A{\{G\}},\quad X \mapsto X(G)
    \]
    admits left and right adjoints, denoted by $e_{G,\bullet}$ and $t_{G,\bullet}$ respectively, see \cite[Lemma 2.9]{PolStrickland2022}. For brevity, we set $e_G \coloneqq e_{G,k[\Out(G)]}$ and $t_G \coloneqq t_{G,k[\Out(G)]}$. By \cite{PolStrickland2022}, we have explicit formulas
    \begin{equation}\label{eq-formula-eg-tg}
    \begin{aligned}
    e_{G,V} &= k[\Hom_{\cat U}(-,G)]\otimes_{k[\Out(G)]} V,\\
    t_{G,V} &= \Hom_{k[\Out(G)]}\bigl(k[\Hom_{\cat U}(G,-)],V\bigr).
\end{aligned}
\end{equation}
    By Maschke's theorem it follows that the above adjunctions descend to the derived category without needing to be derived:
    \[
    \begin{tikzcd}[column sep=2cm]
        \D{\cat{U}} \ar[r, "\ev_G" description] & \D{\{G\}}. \ar[l, yshift=2mm, "e_{G,\bullet}"'] \ar[l, yshift=-2mm, "t_{G,\bullet}"]
    \end{tikzcd}
    \]
\end{Def}
\begin{Rem}\label{rem-inj-proj}
    For any $\Out(G)$-representation $V$, the object $e_{G,V}$ is projective while $t_{G,V}$ is injective. If $\cat U$ is a multiplicative global family, then the $e_G$'s are also injective by \cite[Proposition 15.1]{PolStrickland2022}.
\end{Rem}

\begin{Rem}\label{rem-eGV-compact}
    For any $G\in \cat U$, any $\Out(G)$-representation $V$, and any $X \in \D{\cat U}$, we have 
    \[
    \Hom_{\D{\cat U}}(e_{G,V}, X) \cong \Hom_{k[\Out(G)]}(V, H_0X(G)).
    \]
    Thus $e_{G,V}$ is compact in $\D{\cat U}$ as long as $V$ is finite-dimensional. 
\end{Rem}

\begin{Rem}\label{rem:eG-change-of-family}
    Let $i\colon \cat{U} \to \cat{V}$ be an inclusion, and let $G \in \cat{U}$. A priori, the objects $e_{G,V}$ depend on the ambient family, so one may write $e_{G,V}^\cat{U}$ or $e_{G,V}^\cat{V}$ to indicate this. However, for any $G \in \cat{U}$ and any $\Out(G)$-representation $V$, we have $i_!(e_{G,V}^\cat{U}) = e_{G,V}^\cat{V}$ since both $i_!(e_{G,\bullet}^\cat{U})$ and $e_{G,\bullet}^\cat{V}$ are left adjoint to evaluation at $G$. As such, there is generally no harm in dropping the superscript indicating the ambient family.
\end{Rem}

We finish this subsection by recording some properties of the derived category of global representations.
\begin{Prop}\label{prop-compact-gen-DU}
    Let $\cat U \subseteq \cat G$ be a family. 
    \begin{itemize}
    \item[(a)] The derived category $\D{\cat U}$ is compactly generated by the set 
    \[
    \{e_G \mid G \in \cat{U}\}.
    \] 
    \item[(b)]  The full subcategory of compact objects $\D{\cat{U}}^c$ is closed under tensor products. If in addition $\unit \in \D{\cat U}$ is compact, then $\D{\cat U}^c$ inherits a symmetric monoidal structure from $\D{\cat U}$.
    \end{itemize}
\end{Prop}
\begin{proof}
    Part (a) follows easily from \cref{rem-eGV-compact}. Part (b) is proved in \cite[Proposition 2.4]{BBPSW2025bpp}.
\end{proof}

\begin{Rem}
 Although $\unit \in \D{\cat{U}}$ need not be compact in general, this often holds, for example if $\cat{U}$ contains the trivial group $1$ in which case $\unit = e_1$; see \cite[Proposition 3.21]{BBPSWstructural} for a more general criterion.
\end{Rem}
In order to be able to apply the general theory of tensor triangular geometry we will work under the following:

\begin{Hyp}\label{hyp2}
   Let $\cat{U}\subseteq \cat G$ be a subcategory which is full, replete, and widely closed, and for which the tensor unit of $\D{\cat{U}}$ is compact. By \cref{prop-compact-gen-DU} this ensures that $\D{\cat{U}}$ satisfies \cref{hyp:compacts-are-tt} so that we may freely apply the results from \cref{sec:general-behaviour}.
\end{Hyp}

\subsection{Characteristic representations}
The following homological support was introduced in \cite[Definition 4.5]{BBPSW2025bpp}, and its basic properties are recorded in \cite[Lemma 4.8]{BBPSW2025bpp}.

\begin{Def}\label{def:hsupp}
    Let $X \in \D{\cat U}$. The homological support of $X$ is
\[\hsupp(X) \coloneqq \SET{G \in \pi_0\cat U}{X(G) \not \simeq 0},\]
viewed as a subset of the discrete space $\pi_0\cat U$ of isomorphism classes of objects of $\cat{U}$. For any collection $\cat X$ of objects, we set
\[
\hsupp(\cat X) = \bigcup_{X \in \cat X}\hsupp(X).
\]
\end{Def}
\begin{Exa}\label{ex:hsupp_e_and_t}
   For any $G \in \cat U$ and $\Out(G)$-representation $V \ne 0$, one has that 
   \[
   \hsupp(e_{G,V})=\ua\{G\} \quad \mathrm{and} \quad \hsupp(t_{G,V})\subseteq \da\{G\};
   \]
   compare the formulas given in \eqref{eq-formula-eg-tg}. For the regular representation, the right-hand inclusion is in fact an equality.  
\end{Exa}
\begin{Def}\label{ref:char-rep}
    Given $G \in \cat U$ and $V$ an $\Out(G)$-representation, we denote the corresponding characteristic representation in $\A{\cat U}$ by $\Char_{G,V}$, characterized by
    \[
    \Char_{G,V}(H) = \begin{cases}
        V \otimes_{k[\Out(G)]} k[\Hom_{\cat U}(H,G)] &\text{ if } H \cong G \\
        0 & \text{ if } H \not \cong G
    \end{cases}
    \]
    for all $H \in \cat U$ together with the structure maps described in \cite[Definition 2.10]{BBPSW2025bpp}. For $W \in \D{k[\Out(G)]}$, we define $\chi_{G,W} \coloneqq e_{G,W} \otimes \chi_{G,k}$.
\end{Def}
\begin{Lem}\label{lem:deltahsupp}
    For any $X \in \D{\cat U}$, we have
        \[
            \hsupp(X) = \SET{G \in \pi_0\cat U}{\Char_{G,k} \otimes X \neq 0}.
        \]
\end{Lem}
\begin{proof}
   We have $X \otimes \Char_{G,k} \cong \Char_{G,X(G)}$ using that the tensor product is pointwise and \Cref{ref:char-rep}, which gives the claimed equality.
\end{proof}

\begin{Lem}\label{lem:deltaidealminimality}
    For any $G \in \cat U$ and any non-zero $\Out(G)$-representation $V$, the localizing ideal $\loct{\Char_{G,V}}$ is minimal in $\D{\cat U}$ and is independent of $V$.
\end{Lem}
\begin{proof}
    To see that $\loct{\Char_{G,V}}$ is independent of $V$, observe that we have $\Char_{G,V} \otimes e_G \cong \Char_{G,V \otimes k[\Out(G)]}$. Since $V \otimes k[\Out(G)]$ is a free $k[\Out(G)]$-module and every non-zero $\Out(G)$-representation $W$ is a retract of a coproduct of copies of it, we have $\Char_{G,W} \in \loct{\Char_{G,V}}$. Therefore, by symmetry $\loct{\Char_{G,V}} = \loct{\Char_{G,W}}$ for all non-zero $V, W$.

    For minimality, let $0 \neq X \in \loct{\Char_{G,V}}$. Since $\SET{Y}{\hsupp(Y) \subseteq \{G\}}$ is a localizing ideal containing $\Char_{G,V}$, we have $\hsupp(X) = \{G\}$, so $X(G) \not\simeq 0$. Now $X \otimes \Char_{G,k} \cong \Char_{G,X(G)}$, and since $k[\Out(G)]$ is semisimple, $X(G) \simeq \bigoplus_i \Sigma^iH_i(X(G))$, so $\Char_{G,H_i(X(G))} \in \loct{X}$ for all $i$, with $H_i(X(G)) \neq 0$ for some $i$. By the first part, $\Char_{G,V} \in \loct{X}$ and hence $\loct{X} = \loct{\Char_{G,V}}$.
\end{proof}
\begin{Rem}
  In fact, one can improve the above result and show that for any finite collection of finite groups $G_1,\ldots, G_n\in \cat U$  and non-zero representations $V_1, \ldots,V_n$ we have
\[
\loct{\Char_{G_i,V_i}\mid 1\leq i\leq n} = \SET{Y\in \D{\cat U}}{\hsupp(Y) \subseteq \{G_1,\ldots,G_n\}}.
\]
We leave the details to the interested reader.  
\end{Rem}
\begin{Lem}\label{lem:ideal_delta}
    Let $\cat L \subseteq \D{\cat U}$ be a localizing ideal and let $G \in \hsupp(\cat L)$. Then $\Char_{G,W} \in \cat L$ for all $W \in \D{k[\Out(G)]}$; in particular, for all $\Out(G)$-representations. Consequently,
        \[
            \loct{\Char_{H,k} \mid H \in \hsupp(\cat L)} \subseteq \cat L.
        \]
\end{Lem}
\begin{proof}
    Choose $X \in \cat L$ with $X(G) \not\simeq 0$. By \cref{lem:deltahsupp}, $\Char_{G,k} \otimes X$ is a non-zero object of $\loct{X} \cap \loct{\Char_{G,k}}$, so $\loct{\Char_{G,k}} \subseteq \loct{X} \subseteq \cat L$ by minimality (\cref{lem:deltaidealminimality}). Since $\cat L$ is an ideal, $\Char_{G,W} = e_{G,W} \otimes \Char_{G,k} \in \cat L$ (\cref{ref:char-rep}).
\end{proof}

\subsection{Torsion ideals}
In this subsection we introduce torsion and non-torsion ideals together with some of their key features.

\begin{Def}[{\cite[Definition 12.1]{PolStrickland2022}}]\label{def:torsion}
    Let $X \in \A{\cat U}$. An element $x \in X(G)$ is \emph{torsion} if there exist $H \in \cat U$ and $f \in \Hom_{\cat U}(H,G)$ such that $f^*(x) = 0$, and \emph{non-torsion} otherwise. The object $X$ is \emph{torsion} if all of its
    elements are torsion, and \emph{torsion-free} if it contains no non-zero torsion element; equivalently, $\alpha^*\colon X(G)\to X(H)$ is injective for all $G,H\in\cat U$ and $\alpha\in\Hom_{\cat U}(H,G)$.
\end{Def}
\begin{Exa}\label{ex:eG-tf}
    For any $G \in \cat U$ and $\Out(G)$-representation $V$, the object $e_{G,V}$ is torsion-free. If there exists $H \in \cat U$ such that $H \gg G$ but $H \not \cong G$, then $t_{G,V}$ and $\chi_{G,V}$ are torsion. 
\end{Exa}

\begin{Rem}\label{rem-colimit-tower}
  As discussed in \cite[Section 12]{PolStrickland2022}, the torsion objects are well-behaved (e.g., they form a localizing ideal) if we additionally assume that the family $\cat{U}$ admits a colimit tower, see \cite[Definition 9.5]{PolStrickland2022}. This is a mild condition satisfied by most families considered in this paper, including cyclic $p$-groups and elementary abelian $p$-groups (see \cref{rem-linear-colimit-tower}), or more generally any family $\cat U\subseteq \cat G$ which is closed under subgroups and finite products, see \cite[Section 9]{PolStrickland2022}. 
\end{Rem}
\begin{Def}\label{def:torsionideals}
 A localizing ideal $\cat L \subseteq \D{\cat U}$ is \emph{torsion} if every object in $\cat L$ has torsion homology, and we write $\Ideals^{\tors}(\D{\cat U})$ for the collection of torsion ideals in $\D{\cat U}$. If $\cat L$ is not a torsion ideal, i.e., contains at least one object which is not torsion, then it is said to be \emph{non-torsion}. We write $\Ideals^{\nt}(\D{\cat U})$ for the non-torsion ideals in $\D{\cat U}$. Finally, we define the \emph{torsion subcategory}
        \[
            \D{\cat U}^{\tors} \subseteq \D{\cat U},
        \]
    as the full subcategory of $\D{\cat U}$ on objects with torsion homology.
\end{Def}

\begin{Prop}\label{prop:torsionideal_smashing}
    Let $\cat U\subseteq\cat G$ be a multiplicative global family. A torsion ideal $\cat L \subseteq \D{\cat U}$ is smashing if and only if it is the zero ideal. 
\end{Prop}
\begin{proof}
    Let $G \in \cat U$ and $L \in \cat L$. Since $\cat U$ is a multiplicative global family, $e_G$ is injective in $\A{\cat U}$ (\cref{rem-inj-proj}), so
        \[
            \Hom_{\D{\cat U}}(L,e_G) \cong \Hom_{\A{\cat U}}(H_0L,e_G).
        \]
    As $H_0L$ is torsion and $e_G$ is torsion-free, the right-hand side vanishes by \cite[Lemma 12.11]{PolStrickland2022}. Applying this to $\Sigma^nL \in \cat L$ for all $n \in \Z$ shows that $e_G \in \cat L^{\perp}$. Since $\cat L$ is smashing, $\cat L^{\perp}$ is a localizing subcategory by \cref{lem:smashing_locals}. As $\cat{L}^\perp$ contains the generators $e_G$ for each $G \in \cat U$, we have $\cat L^{\perp} = \D{\cat U}$ and hence $\cat L = \{0\}$.
\end{proof}
    We now introduce a well-behaved class of families. Recall that we write $G \gg H$ if and only if there exists a surjective group homomorphism $G \twoheadrightarrow H$.
\begin{Def}\label{def-linear}
    We say that a family $\cat U\subseteq \cat G$ is \emph{linear} if:
    \begin{enumerate}
    \item there is an isomorphism of posets $(\pi_0\cat U, \gg)\simeq (\bbN, \geq)$.
    \item the \emph{transitivity condition} holds: for every diagram $G \xrightarrow{\alpha} H \xleftarrow{\beta} G$ in $\cat U$ there exists $\gamma \in \Hom_{\cat U}(G,G)$ making the following diagram commute:
    \[
    \begin{tikzcd}
        G \arrow[dr,two heads, "\alpha"'] \arrow[rr, dotted, two heads, "\gamma"] & & G \arrow[dl,"\beta", two heads] \\
        & H & 
    \end{tikzcd}
    \]
    \end{enumerate}
\end{Def}
\begin{Exa}
    We leave it to the reader to verify that the family of cyclic $p$-groups and the family of elementary abelian $p$-groups are linear.
\end{Exa}
\begin{Rem}\label{rem-linear-colimit-tower}
    It is immediate from the definition that linear families admit a colimit tower as in \cite[Definition 9.5]{PolStrickland2022}, so we are in the setting of \cite[Section 12]{PolStrickland2022}, and we can freely cite their results.
\end{Rem}

We now highlight a few important consequences of being linear.
\begin{Lem}\label{rem-unit-injective}
   If $\cat U$ is linear, then the unit object $\unit \in \A{\cat U}$ is injective.
\end{Lem}
\begin{proof}
    By \cref{rem-linear-colimit-tower} we know that $\cat U$ admits a colimit tower. Therefore we conclude by combining \cite[Proposition 9.1]{PolStrickland2022} and \cite[Proposition 9.7]{PolStrickland2022}. 
\end{proof}
\begin{Prop}\label{prop:torsionfreeretract}
    Suppose that $\cat U$ is linear. Consider some $X \in \D{\cat U}$ such that there exists some $n \in \Z$, $G \in \cat U$, and some non-torsion element $x \in H_n(X)(G)$. Then $\Sigma^n e_G$ is a retract of $e_G \otimes e_G \otimes X$ in $\D{\cat U}$.
\end{Prop}
\begin{proof} 
    We first observe that the element $x \in H_n(X)(G) \cong \Hom_{\D{\cat U}}(\Sigma^n e_G, X)$ defines a map 
        \[
            f_x \colon\Sigma^n e_G \to X, \quad [\alpha] \mapsto \alpha^*(x)
        \]
    in $\D{\cat{U}}$. Let $\Delta \colon e_G \to e_G \otimes e_G \otimes e_G$ denote the threefold diagonal map, which exists because $e_G = k[\Hom_{\cat U}(-,G)]$. We claim that the composite 
        \[
            \Sigma^n e_G \xrightarrow{\Sigma^n\Delta}e_G \otimes e_G \otimes \Sigma^n e_G \xrightarrow{e_G \otimes e_G \otimes f_x} e_G \otimes e_G \otimes X
        \]
    admits a retraction.  Since $\unit$ is injective by \cref{rem-unit-injective}, and $e_G\otimes-$ is exact, we have
    \[
        \Hom_{\D{\cat U}}(e_G \otimes X, \Sigma^n\unit)\cong\Hom_{\A{\cat U}}(e_G \otimes H_n(X), \unit).
    \]
    By \cite[Corollary 12.5]{PolStrickland2022} there exists $u \colon e_G \otimes X \to \Sigma^n \unit$ with $u(1 \otimes x)=1$, where $1 = \mathrm{id}_G \in e_G(G)$. The required retraction is given by 
        \[
            e_G \otimes e_G\otimes X \xrightarrow{e_G \otimes u} \Sigma^n e_G,
        \]
    as is easily verified.
\end{proof}

\begin{Lem}\label{lem:torsionideal}
    If $\cat U$ is linear, then $\D{\cat U}^{\tors}$ is an ideal in $\D{\cat U}$. 
\end{Lem}
\begin{proof}
    By \cite[Lemmas 12.12 and 12.13]{PolStrickland2022}, the collection of torsion objects in $\A{\cat U}$ forms a localizing ideal, i.e., is closed under direct sums, subobjects, quotients,  extensions, and tensoring with arbitrary objects from $\A{\cat U}$. It follows from the long exact sequence in homology that $\D{\cat U}^{\tors}$ is a localizing subcategory of $\D{\cat U}$. It is also closed under tensoring with arbitrary objects since the tensor product is exact and computed termwise. 
\end{proof}

\section{$\otimes$-smashing ideals and support}
In this section, we study the $\otimes$-smashing ideals of $\D{\cat{U}}$. We give a necessary condition on the homological support of $\otimes$-smashing ideals, and use this to classify when all smashing ideals are $\otimes$-smashing. \Cref{hyp2} is in place throughout.

We begin by giving a class of examples of $\otimes$-smashing ideals. In order to do so, we require the following lemma.
\begin{Lem}\label{lem-wide-decomposition}
    For any $\cat U$ and $G \in \cat U$, we have 
    \[
    \loct{e_H \mid H \in \ua\{G\}}=\loct{e_G} \subseteq \D{\cat U}.
    \]
\end{Lem}
\begin{proof}
    The containment from right to left is clear, so we just need to argue that if $H \in \ua\{G\}$ then $e_{H}\in \loct{e_G}$. By \cite[Proposition 4.11]{PolStrickland2022} we have a decomposition
    \[
    e_G \otimes e_H =\bigoplus_{K} e_{K, V_K}
    \]
    where $K$ runs over the conjugacy classes of wide subgroups of $G\times H$ in $\cat U$, and $V_K$ is an $\Out(K)$-representation. Recall that $K$ is wide if the maps $K \subseteq G\times H \to H$ and $K \subseteq G\times H \to G$ are surjective. Since $H \in \ua\{G\}$, there exists an epimorphism $\alpha \colon H \to G$, and its graph subgroup $\Gr(\alpha)\cong H$ is a wide subgroup of $G \times H$. Therefore $e_{H,V_H}\in \loct{e_G}$. By \cite[Lemma 2.9]{BBPSW2025bpp}, we deduce $e_H \in \loct{e_G}$ giving the final containment.  
\end{proof}

\begin{Lem}\label{lem:eS_osmashing}
    Let $\cat U$ be a family and let $S \subseteq \pi_0\cat U$ be closed upwards. Then $\loct{e_H \mid H \in S}$ is $\otimes$-smashing, and its local objects are those $X\in \D{\cat U}$ with $X(H) \simeq 0$ for all $H\in S$. In particular, $\loct{e_G}$ is $\otimes$-smashing for every $G \in \cat U$.
\end{Lem}
\begin{proof}
    Write $i$ and $j$ for the inclusions of $\cat{U}\setminus S$ and $S$ into $\cat U$. By the recollement of \cref{lem-change-families}(e), the essential image of $j_!$ is the localizing subcategory $\ker(i^*)$, and its local objects form the essential image of $i_*$, namely the objects vanishing on $S$. Since $i^*$ is symmetric monoidal, $\ker(i^*)$ is an ideal. It is generated as a localizing subcategory by the objects $j_!e_H \simeq e_H$ for $H \in S$ (\cref{rem:eG-change-of-family}), so it equals $\loct{e_H \mid H \in S}$. The local objects form an ideal since $i_*$ commutes with tensor products (\cref{lem-change-families}(b)). Therefore $\loct{e_H \mid H \in S}$ is $\otimes$-smashing by \cref{lem:tensorsmashingideals}. The final claim is the case $S = \ua\{G\}$, using \cref{lem-wide-decomposition}.
\end{proof}

We now study the homological support of $\otimes$-smashing ideals. Let $\cat U$ be a family and $G\in\cat U$ and recall that the corresponding injective $t_G$ from \cref{def-eg-tg} has
    \[
        \hsupp(t_G) = \da\{G\} \coloneqq \{H \in \cat U \mid \Hom_{\cat U}(G,H)\neq \emptyset\}, 
    \]
the downclosure of $\{G\}$ in $\cat U$.

\begin{Lem}\label{lem:inj_local}
    Consider a localizing ideal $\cat L \subseteq \D{\cat U}$ and let $G \in \cat U$. Then
        \[
            t_G \in \cat L^{\perp} \iff G \notin \hsupp(\cat L).
        \]
\end{Lem}
\begin{proof}
    Let $X \in \D{\cat U}$ and $i \in \bbZ$. Using the adjunction $\ev_G \dashv t_{G,\bullet}$ of \cref{def-eg-tg}, the semisimplicity of $k[\Out(G)]$, and the isomorphism $\Hom_{k[\Out(G)]}(W, k[\Out(G)]) \cong \Hom_k(W,k)$ for a finite group, we obtain
        \[
            \Hom_{\D{\cat U}}(\Sigma^{i}X, t_G)  
            \cong \Hom_k(H_{-i}(X(G)),k).
        \]
    Hence $\Hom_{\D{\cat U}}(\Sigma^i X, t_G) = 0$ for all $i$ if and only if $X(G) \simeq 0$, that is, if and only if $G \notin \hsupp(X)$. Since $t_G \in \cat L^\perp$ precisely when $\Hom_{\D{\cat U}}(\Sigma^i X, t_G) = 0$ for all $X \in \cat L$ and $i \in \bbZ$, this gives the claim.
\end{proof}

\begin{Prop}\label{prop:osmashingideals_hsupp}
    If a localizing ideal $\cat L \subseteq \D{\cat U}$ is $\otimes$-smashing, then $\hsupp(\cat L)$ is closed upwards in $\pi_0 \cat U$.
\end{Prop}
\begin{proof}
    We prove the contrapositive. Suppose $\hsupp(\cat L)$ is not closed upwards, so that there is a surjection $H \twoheadrightarrow G$ with $G \in \hsupp(\cat L)$ and $H \notin \hsupp(\cat L)$. Then $t_H$ is $\cat L$-local by \cref{lem:inj_local}, whereas  $\Char_{G,k} \in \cat L$ by \cref{lem:ideal_delta}. The surjection $H \twoheadrightarrow G$ ensures that $t_H(G) \neq 0$, so $\Char_{G,k}\otimes t_H$ is a non-zero object of $\cat L$. It therefore cannot be $\cat L$-local. Thus local objects are not closed under tensoring, and $\cat L$ is not $\otimes$-smashing by~\Cref{lem:tensorsmashingideals}.
\end{proof}

As a consequence of this result, we show that every smashing ideal is $\otimes$-smashing if and only if $\D{\cat U}$ is rigidly-compactly generated. 
\begin{Prop}\label{prop-rigid}
    The following are equivalent:
    \begin{enumerate}
        \item every smashing ideal $\cat L$ in $\D{\cat U}$ is $\otimes$-smashing;
        \item every finite ideal $\cat{L}$ in $\D{\cat U}$ is $\otimes$-smashing;
        \item $\cat U$ is a finite groupoid;
        \item $\D{\cat U}$ is rigidly-compactly generated. 
    \end{enumerate}
\end{Prop}
\begin{proof}
    The equivalence of $(c)$ and $(d)$ is \cite[Theorem 8.7]{BBPSWstructural}. We also have $(d) \Rightarrow (a)$ by \Cref{lem:rigidtensorsmashing} and $(a) \Rightarrow (b)$ by \cref{prop:finiteidealssmashing}. To see that $(b) \Rightarrow (c)$, suppose that $\cat U$ has a non-invertible morphism $H \twoheadrightarrow G$. We claim that the cofibre $c$ of $e_{H,e_G(H)} \to e_G$ is compact with $G \in \hsupp(c)$ and $H \not \in \hsupp(c)$. Indeed, the map is the counit of $e_{H,-}\dashv \mathrm{ev}_H$, so it is an isomorphism at $H$ and $e_{H,e_G(H)}(G)=0$ because $\Hom_{\cat U}(G,H)=\emptyset$.
    Then $\cat L \coloneqq \loct{c}$ is finite, but $\hsupp(\cat L) = \hsupp(c)$ is not upwards closed, hence $\cat L$ is not $\otimes$-smashing by \cref{prop:osmashingideals_hsupp}. Thus, if $(b)$ holds, $\cat U$ must be a groupoid, and the additional assumption that $\unit \in \D{\cat U}$ is compact means that the groupoid must be finite (see the proof of \cite[Theorem 8.7]{BBPSWstructural}). 
\end{proof}
\begin{Rem}
    The assumption that $\unit \in \D{\cat U}$ is compact contained in \cref{hyp2} is only used in the proof of the implication $(b) \Rightarrow (c)$. However, it is necessary: for an infinite groupoid, $(a)$ and $(b)$ hold, but $(c)$ and $(d)$ both fail. 
\end{Rem}

\section{First examples}\label{sec-first-example}

In this section, we start the classification of various types of ``big'' ideals of the derived category of global representations. Recall from \cite[Definition 4.12]{BBPSW2025bpp} that given a family $\cat U\subseteq \cat G$ and $G \in \cat U$, there is a \emph{group prime} 
\[
\mathfrakp_{G}=\{X \in \D{\cat U}^c \mid H_*(X(G))=0\} \in \Spc(\D{\cat U}^c).
\]
In fact, this construction gives rise to a well-defined injective \emph{group prime map}:
\begin{equation}\label{eq-group-prime-map}
    \mathfrakp_\bullet \colon \pi_0 \cat U \hookrightarrow\Spc(\D{\cat U}^c), \quad G \mapsto \mathfrakp_G
\end{equation}
see \cite[Section 4]{BBPSW2025bpp} for more details. In the paper \cite{BBPSW2025bpp} the authors showed that the tt-geometry of $\D{\cat U}^c$ is controlled by the group primes in the following two cases:
\begin{enumerate}
    \item $\cat U$ is essentially finite;
    \item $\cat U$ consists of the cyclic groups of prime order and the trivial group. 
\end{enumerate}
We therefore start our classification of ``big'' ideals with these two families. Recall that \cref{hyp2} is in place throughout.

\subsection{Essentially finite families}
In this section we study the case when $\cat{U}$ is essentially finite, that is, contains only finitely many isomorphism classes of objects.
We start our classification program by recalling the description of the Balmer spectrum and the associated classification of thick ideals. 

\begin{Thm}
    Let $\cat U$ be an essentially finite family. Then the group prime map \eqref{eq-group-prime-map} is a homeomorphism
    \[
    \mathfrakp_\bullet \colon \pi_0 \cat U \xrightarrow{\sim}\Spc(\D{\cat U}^c)
    \]
    where we equip the domain with the discrete topology. 
    Moreover, any thick ideal in $\D{\cat U}^c$ is radical, and the homological support induces an order-preserving bijection 
    \[
    \hsupp\colon \tIdeals(\D{\cat U}^c) \xrightarrow{\sim} {\begin{Bmatrix}
                    \text{subsets of } \pi_0\cat{U}
                \end{Bmatrix}}.
    \]
\end{Thm}
\begin{proof}
    See \cite[Theorem 5.3]{BBPSW2025bpp}.
\end{proof}

We now move towards the classification of localizing ideals. 
\begin{Lem}\label{rem:essfin_charcompact}
    If $\cat{U}$ is essentially finite, then for each $G \in \cat{U}$, the object $\Char_{G,k} \in \D{\cat{U}}$ is compact. 
\end{Lem}
\begin{proof}
    See \cite[Lemma 5.1]{BBPSW2025bpp}.
\end{proof}

\begin{Thm}\label{thm:finitefam_ideals}
    Let $\cat{U}$ be an essentially finite family. Then homological support induces an order-preserving bijection
        \[
            \hsupp\colon \Ideals(\D{\cat{U}}) \xrightarrow{\sim} 
                {\begin{Bmatrix}
                    \text{subsets of } \pi_0\cat{U}
                \end{Bmatrix}.}
        \]
    The inverse sends a subset $S \subseteq \pi_0\cat{U}$ to the localizing ideal generated by $\SET{\Char_{G,k}}{G \in S}$.
\end{Thm}
\begin{proof}
    The result follows from the claim that, for $X \in \D{\cat{U}}$, we have 
        \[
            \loct{X} = \loct{\SET{\Char_{G,k}}{G \in \hsupp(X)}}.
        \]
        This is proven in the same way as \cite[Proposition 5.2]{BBPSW2025bpp}, replacing thick ideals by localizing ideals. The argument there does not use compactness of $X$. Indeed, the induction is on $|\hsupp(X)|$, which is finite for every $X \in \D{\cat{U}}$, and the only input about $X$ is that $X(H) \simeq 0$ for $H \notin \hsupp(X)$.
\end{proof}

\begin{Cor}
    Let $\cat{U}$ be an essentially finite family. Then all localizing ideals in $\D{\cat{U}}$ are finite. In particular, the telescope conjecture holds in $\D{\cat{U}}$.
\end{Cor}
\begin{proof}
    Any localizing ideal $\cat{L}$ of $\D{\cat{U}}$ has the form $\cat{L} = \loct{\Char_{G,k} \mid G \in S}$ for some subset $S$ of $\pi_0\cat{U}$ by \cref{thm:finitefam_ideals}. Because each $\Char_{G,k}$ is compact by \cref{rem:essfin_charcompact} the claim follows.
\end{proof}

\begin{Cor}
Let $\cat{U}$ be an essentially finite family. A localizing ideal $\cat L \subseteq \D{\cat{U}}$ is $\otimes$-smashing if and only if $\hsupp(\cat L)$ is upwards closed.    
\end{Cor}
\begin{proof}
    Localizing ideals which are $\otimes$-smashing have upwards closed homological support by \cref{prop:osmashingideals_hsupp}. To prove the converse, consider some localizing ideal $\cat L \subseteq \D{\cat{U}}$ with $\hsupp(\cat L)$ upwards closed. Since $\hsupp(e_H) = \ua\{H\}$ by \cref{ex:hsupp_e_and_t}, the ideal $\loct{e_{H} \mid H \in \hsupp(\cat L)}$ has the same homological support as $\cat L$, so \cref{thm:finitefam_ideals} gives
    \[
    \cat L =\loct{e_{H} \mid H \in \hsupp(\cat L)},
    \]
    which is $\otimes$-smashing by \cref{lem:eS_osmashing}.
\end{proof}

We finish this subsection with the following result, which will allow us to obtain classifications of ideals for more general families than essentially finite ones. 

\begin{Prop}\label{lem:eG_reduction_essentially_finite}
    Let $\cat V$ be a family, let $X \in \sfD(\cat V)$ and $G\in\cat V$. Suppose that $\cat F_G\coloneqq \cat{V} \setminus \ua\{G\}$ is essentially finite. 
    Then:
    \begin{itemize}
        \item[(a)] $X \in  \loct{e_G, \SET{\Char_{H,k}}{H \in \hsupp(X)\cap \cat F_G}}$. 
        \item[(b)] If $e_G \in \loct{X}$, then 
        \[
        \loct{X} = \loct{e_G, \SET{\Char_{H,k}}{H \in \hsupp(X)\cap \cat F_G}}.
        \]
    \end{itemize}
\end{Prop}
\begin{proof}
 Write $i\colon \cat F_G \hookrightarrow \cat V$ and $j \colon \ua\{G\} \hookrightarrow \cat V$ for the inclusions. For part (a), consider the fibre sequence 
    \begin{equation}\label{fibreseq}
           j_!j^* X \to X \to i_*i^* X 
    \end{equation}
    from \cref{lem-change-families}(d). Since $\cat F_G$ is essentially finite, we know that 
    \[
    i^*X \in \loct{\Char_{H,k} \mid H \in \hsupp(X)\cap \cat F_G}
    \]
    by \cref{thm:finitefam_ideals}. Since $\cat F_G$ is closed downwards in $\cat V$, we know that $i_*$ is given by extension by zero (see \cref{lem-change-families}(b)). It follows that $i_*$ preserves tensors and the characteristic objects, giving 
    \[
    i_*i^*X \in \loct{\Char_{H,k} \mid H \in \hsupp(X)\cap \cat F_G}.
    \]
    We next show that $j_!j^*X \in \loct{e_G}$. The objects $e_H$ for $H \in \ua\{G\}$ form a set of compact generators for $\D{\ua\{G\}}$ (\cref{prop-compact-gen-DU}(a)), so $j^*X \in \Loc\langle e_H \mid H \in \ua\{G\}\rangle$. The functor $j_!$ preserves colimits, and $j_!e_H \simeq e_H$ by \cref{rem:eG-change-of-family}. Hence
    \[
    j_!j^*X \in \Loc\langle e_H \mid H \in \ua\{G\}\rangle \subseteq \loct{e_H \mid H \in \ua\{G\}} = \loct{e_G},
    \]
    where the equality is \cref{lem-wide-decomposition}. Using the fibre sequence \eqref{fibreseq} and the above claims we obtain the final containment 
    \[
    X \in\loct{e_G, \SET{\Char_{H,k}}{H \in \hsupp(X)\cap \cat F_G}}.
    \]
 
  For part (b), the inclusion $\subseteq$ follows from part (a). For $\supseteq$, we have $e_G \in \loct{X}$ by assumption, and $\Char_{H,k} \in \loct{X}$ for every $H \in \hsupp(X)$ by \cref{lem:ideal_delta}.
\end{proof}

\subsection{Cyclic groups of prime order}
In this subsection, we study the case where $\cat U=\Cprime$ is the family of cyclic groups of prime order and the trivial group $1$. As before, we start with the description of the Balmer spectrum and the corresponding classification of thick ideals. 

\begin{Not}
  We denote by $\pi_0\widehat{\Cprime}$ the set $\pi_0\Cprime$ with the following topology: a subset $U \subseteq \pi_0\Cprime$ is open if and only if $1 \notin U$, or $1 \in U$ and $U$ is cofinite. In other words, $\pi_0 \widehat{\Cprime} $ is the one-point compactification of the infinite discrete set $\pi_0\Cprime\setminus\{1\}$, with $1$ as
the accumulation point.  
\end{Not}

\begin{Thm}\label{thm:cpr_spc}
    The group prime map \eqref{eq-group-prime-map} induces a homeomorphism 
    \[
    \mathfrakp_\bullet \colon \pi_0\widehat{\Cprime} \xrightarrow{\sim}\Spc(\D{\Cprime}^c). 
    \]
    Moreover, any thick ideal in $\D{\Cprime}^c$ is radical, and the homological support induces an order-preserving bijection
    \[
    \hsupp\colon \tIdeals(\D{\Cprime}^c) \xrightarrow{\sim} {\begin{Bmatrix}
                    \text{open subsets of } \pi_0\widehat{\Cprime}
                \end{Bmatrix}}.
    \]
\end{Thm}
\begin{proof}
    See \cite[Theorem 12.5 and Examples 12.8]{BBPSW2025bpp}.
\end{proof}

\begin{Rem}
    Using \cref{thm:cpr_spc} one can immediately deduce that $\Char_{G,k} \in \D{\Cprime}$ is compact if and only if $G \neq 1$.
\end{Rem}
Next, we discuss the classification of localizing ideals.
\begin{Thm}\label{thm:cpr_ideals}
    Homological support induces a bijection
        \[
            \hsupp\colon \Ideals(\D{\Cprime}) \xrightarrow{\sim} 
                {\begin{Bmatrix}
                    \text{subsets of } \pi_0\Cprime
                \end{Bmatrix}}.
        \]
    The inverse sends a subset $S \subseteq  \pi_0\Cprime$ to the ideal generated by $\SET{\Char_{G,k}}{G \in S}$.
\end{Thm}
\begin{proof}
    It suffices to show that, for any $X \in \D{\Cprime}$, we have an equality
        \[
            \loct{X} = \loct{\SET{\Char_{G,k}}{G \in \hsupp(X)}}.
        \]
    The canonical generator of $\unit(C_p) \cong k$ induces, for varying $p$, the following canonical cofibre sequence 
        \begin{equation}\label{eq:cpr_fundamentalseq}
            \bigoplus_{p \text{ prime}}\Char_{C_p,k} \to \unit \to \Char_{1,k}.
        \end{equation}
    Tensoring this with $X \in \D{\Cprime}$ implies (via \cref{lem:deltahsupp})
        \[
            \loct{X} \subseteq \loct{\SET{X\otimes \Char_{G,k}}{G \in \hsupp(X)}} = \loct{\SET{\Char_{G,k}}{G \in \hsupp(X)}},
        \]
    where the equality uses \cref{lem:deltaidealminimality}. The reverse inclusion follows from the ideal property, thereby verifying the claim and thus the theorem.     
\end{proof}

\begin{Rem}
    The proof of this result in particular establishes a version of the local-to-global principle. Coupled with the minimality of the ideals $\loct{\Char_{G,k}}$ from \cref{lem:deltaidealminimality}, it is therefore analogous to the approach to classification of ideals in the rigid setting via \emph{stratification}. We will see in the examples below that this approach does not naively generalize to other examples of global representation categories for one-parameter families.  
\end{Rem}

As a consequence of \cref{thm:cpr_spc,thm:cpr_ideals}, we obtain the following classifications of finite and $\otimes$-smashing ideals in $\D{\Cprime}$.

\begin{Cor}\label{cor:cpr_finiteideals}
    A localizing ideal $\cat L \subseteq \D{\Cprime}$ is finite if and only if $\hsupp(\cat L) \subseteq \pi_0\widehat{\Cprime}$ is open in the topology of \Cref{thm:cpr_spc}.
\end{Cor}
\begin{proof}
    Suppose first that $\cat L$ is finite, so that $\cat L = \Loc\langle\cat I\rangle$ for the thick ideal $\cat I = \cat L \cap \D{\Cprime}^c$ by \cref{cor:finiteideals}. Therefore $\hsupp(\cat L) = \hsupp(\cat I)$ is open by \cref{thm:cpr_spc}. Conversely, if $\hsupp(\cat L)$ is open, then \cref{thm:cpr_spc} provides a thick ideal $\cat I$ with $\hsupp(\cat I) = \hsupp(\cat L)$; the finite ideal $\Loc\langle\cat I\rangle$ then has the same homological support as $\cat L$, so $\cat L = \Loc\langle\cat I\rangle$ by \cref{thm:cpr_ideals}.
\end{proof}

\begin{Cor}
    A proper ideal $\cat L \subseteq \D{\Cprime}$ is $\otimes$-smashing if and only if $1 \notin \hsupp(\cat L)$.
\end{Cor}
\begin{proof}
    Let $\cat L$ be a proper $\otimes$-smashing ideal. By \cref{prop:osmashingideals_hsupp}, $\hsupp(\cat L)$ is closed upwards, so if $1 \in \hsupp(\cat L)$ then $\hsupp(\cat L) = \pi_0 \Cprime$ and $\cat L=\D{\Cprime}$ by \cref{thm:cpr_ideals}, a contradiction. Conversely, suppose that $1 \notin \hsupp(\cat L)$. Then $\hsupp(\cat L)$ is closed upwards, and $\hsupp(e_{C_p}) = \{C_p\}$ by \cref{ex:hsupp_e_and_t}. Hence $\cat L = \loct{e_{C_p} \mid C_p \in \hsupp(\cat L)}$ by \cref{thm:cpr_ideals}, which is $\otimes$-smashing by \cref{lem:eS_osmashing}.
\end{proof}

Before we proceed to the classification of smashing ideals, we begin with an auxiliary result.
Here and below, $\Hom(-,-)$ without subscript denotes the derived mapping complex in $\D{k}$, so that $H_i\Hom(A,B)\cong\Hom_{\D{\cat U}}(\Sigma^iA,B)$.

\begin{Lem}\label{lem:cpr_char1}
Let $X \in \D{\Cprime}$. There is a fibre sequence
        \[  
    \Hom(\Char_{1,k},X) \to X(1) \to \prod_{p\textup{ prime}}X(C_p)^{\Out(C_p)},
        \]
    where the second map is induced by the structure maps of $X$.
\end{Lem}
\begin{proof}
    Apply $\Hom(-,X)$ to the cofibre sequence \eqref{eq:cpr_fundamentalseq} and use that $\Char_{C_p,k} = e_{C_p,k}$ together with the adjunction $e_{C_p,\bullet} \dashv \ev_{C_p}$ from \cref{def-eg-tg}.
\end{proof}
\begin{Prop}\label{prop:cpr_telescopeconj}
    The telescope conjecture holds for $\D{\Cprime}$: an ideal in $\D{\Cprime}$ is finite if and only if it is smashing.
\end{Prop}
\begin{proof}
    One direction is a special case of \cref{prop:finiteidealssmashing}. For the other implication, assume that $\cat L$ is a smashing ideal in $\D{\Cprime}$. If $1 \notin \hsupp(\cat L)$, then \cref{cor:cpr_finiteideals} shows that $\cat L$ has to be finite. We can therefore reduce to the case that $1 \in \hsupp(\cat L)$. Write 
    \[
    S=\SET{p \text{ prime}}{C_p\notin\hsupp(\cat L)}.
    \]
     In light of \cref{cor:cpr_finiteideals}, in order to show that $\cat L$ is finite, it suffices to show that $S$ is finite. Applying \cref{lem:cpr_char1} to $X = \bigoplus_{s \in S}t_{C_s}$ and using \eqref{eq-formula-eg-tg}, we obtain a fibre sequence  
        \[
            \textstyle\Hom(\Char_{1,k},\bigoplus_{s \in S}t_{C_s}) \to \bigoplus_{s \in S}k \to \prod_{s\in S}k,
        \]
    where the second map is the canonical one. By \cref{lem:inj_local}, $t_{C_s}$ is $\cat L$-local for all $s\in S$, hence so is $\bigoplus_{s \in S}t_{C_s}$ because $\cat L$ is smashing. As $\Char_{1,k} \in \cat{L}$ by \cref{thm:cpr_ideals}, this means that $\Hom(\Char_{1,k},\bigoplus_{s \in S}t_{C_s}) = 0$. Therefore the canonical map $\oplus_{s \in S} k \to \prod_{s \in S} k$ is an isomorphism, showing that $S$ is finite, as desired.
\end{proof}

\section{Linear families}\label{sec-linear}
In this section we classify various types of ideals for linear families such as the family of cyclic $p$-groups and elementary abelian $p$-groups.
\subsection{Abstract result for linear categories}
Recall the definition of linear family from \cref{def-linear}, and that we always work under \cref{hyp2}.
\begin{Thm}\label{thm-linear-not-torsion}
    Let $\cat U$ be a linear family. The homological support induces a bijection
        \[
            \hsupp\colon \Ideals^{\nt}(\D{\cat U}) \xrightarrow{\sim} 
                {\begin{Bmatrix}
                    \text{cofinite subsets of } \pi_0\cat U 
                \end{Bmatrix}}.
        \]
\end{Thm}
\begin{proof}
    Let $X \in \D{\cat U}$ and suppose there is a non-torsion element $x \in H_n(X)(G)$ for some $n \in \Z$ and $G \in \cat U$. By \cref{prop:torsionfreeretract}, we know that $e_G \in \loct{X}$. By the linearity assumption, we can apply \cref{lem:eG_reduction_essentially_finite}(b) as $\cat{F}_G \coloneqq \cat{U} \setminus \ua\{G\}$ is essentially finite to obtain that
        \begin{equation}\label{eq:pea_nontorsionobject}
            \loct{e_G, \SET{\Char_{H,k}}{H \in \cat F_G \cap \hsupp(X)} }= \loct{X}.
        \end{equation}
        In particular, we see that $\hsupp(X)$ is a cofinite subset of $\pi_0\cat U$, showing that the map in the statement is well-defined. 
        
    Now consider an ideal $\cat L \in \Ideals^{\nt}(\D{\cat U})$, i.e., one which contains an object $X$ that is not torsion. Equation \eqref{eq:pea_nontorsionobject} and \cref{lem:ideal_delta} imply the existence of some $G$ such that
        \begin{equation}\label{eq:pea_nontorsionideal}
            \loct{e_G, \SET{\Char_{H,k}}{H \in \cat F_{\cat L}}} \subseteq \cat L,
        \end{equation}
    where $\cat F_{\cat L} = \hsupp(\cat L) \cap \cat F_G$. 

    We claim that the inclusion \eqref{eq:pea_nontorsionideal} is in fact an equality.  Indeed, by \cref{lem:eG_reduction_essentially_finite}(a), we have
    \[
    Y \in \loct{e_G,\SET{\Char_{H,k}}{H \in \cat F_G\cap \hsupp(Y)}} \subseteq \loct{e_G,\SET{\Char_{H,k}}{H \in \cat F_{\cat L}}} 
    \]
    for all $Y \in \cat L$. The classification of the theorem follows.
\end{proof}
\subsection{Cyclic $p$-groups}
Let us focus on the case where $\cat U = \cat C_p$ is the family of cyclic $p$-groups. 

\begin{Not}
    We write $\pi_0\cat C_p^+$ for the one-point compactification of the discrete set $\pi_0 \cat C_p$. We denote the added point by $\infty$. Explicitly, a subset $U \subseteq \pi_0\cat C_p^+$ is open if and only if $\infty \notin U$, or $\infty \in U$ and $U$ is cofinite.
\end{Not}

\begin{Cons}
    We extend the group prime map \eqref{eq-group-prime-map} to the one-point compactification
    \begin{equation}\label{eq-extended-group-prime}
    \begin{tikzcd}
        \pi_0 \cat C_p \arrow[r, "\mathfrakp_\bullet"]\arrow[d, hook]  & \Spc(\D{\cat C_p}^c)\\
        \pi_0\cat C_p^+ \arrow[ur, dotted,"\mathfrakp_\bullet"'] &
    \end{tikzcd}
    \end{equation}
    by setting $\mathfrakp_\infty=\{X\in\D{\cat C_p}^c \mid \colim_n H_*(X(C_{p^n}))=0\}$, see \cite[Construction 10.13]{BBPSW2025bpp}.
\end{Cons}

In this case, we have the following description of the Balmer spectrum and the respective classification of thick ideals. 

\begin{Thm}\label{thm:cyclicp-spectrum}
    The extended group prime map \eqref{eq-extended-group-prime} is a homeomorphism 
    \[
   \mathfrakp_\bullet\colon \pi_0\cat C_p^+  \xrightarrow{\sim} \Spc(\D{\cat C_p}^c).
    \]
     Moreover, any thick ideal in $\D{\cat C_p}^c$ is radical, and the extended homological support from \cite[Construction 10.13]{BBPSW2025bpp} induces an order-preserving bijection
    \[
    \hsupp_{\widehat{\cat C_p}}\colon \tIdeals(\D{\cat C_p}^c) \xrightarrow{\sim} {\begin{Bmatrix}
                    \text{open subsets of } \pi_0\cat C_p^+
                \end{Bmatrix}}.
    \]
\end{Thm}
\begin{proof}
    See \cite[Theorem 12.5 and Example 12.10]{BBPSW2025bpp}.
\end{proof}
Next, we turn to the classification of torsion localizing ideals. We first need some preparation.
\begin{Lem}\label{lem:pcyclic_charcompact}
    For every $G \in \cat C_p$ and every finite-dimensional $\Out(G)$-representation $V$, the characteristic representation $\Char_{G,V}$ is compact in $\D{\cat C_p}$.   
\end{Lem}
\begin{proof}
    Let $G=C_{p^n}$ and $V$ some $\Out(G)$-representation. There is a short exact sequence
        \begin{equation}\label{eq:cyclicp_chi}
            0 \to e_{C_{p^{n+1}},V} \to e_{C_{p^n},V} \to \Char_{C_{p^n},V}  \to 0,
        \end{equation}
    where the first map is induced by the canonical generator of $e_{C_{p^n},k}(C_{p^{n+1}}) \cong k$ and $V$ is viewed as inflated in the left term. This implies the claim.
\end{proof}

\begin{Lem}\label{lem:pcyclic_homseq}
    For $Z \in \D{\cat C_p}$, $G \in \cat C_p$, and $V$ some $\Out(G)$-representation, there is a short exact sequence
        \[
            0 \to \Ext^1_{\A{\cat C_p}}(\Char_{G,V},H_{t+1}Z) \to H_t\Hom(\Char_{G,V},Z) \to \Hom_{\A{\cat C_p}}(\Char_{G,V},H_tZ) \to 0
        \]
    for any $t \in \Z$. 
\end{Lem}
\begin{proof}
    The short exact sequence \eqref{eq:cyclicp_chi} provides a projective resolution of length 1 of $\Char_{G,V}$. Consequently, the spectral sequence
        \[
            \Ext_{\A{\cat C_p}}^s(\Char_{G,V},H_tZ) \implies H_{t-s}\Hom(\Char_{G,V},Z)
        \]
    collapses to the short exact sequence of the lemma.
\end{proof}

\begin{Prop}\label{prop:locX-torsion}
    If $X\in \D{\cat C_p}^{\tors}$, then \[\loct{X}=\loct{\chi_{G,k} \mid G \in\hsupp(X)}.\]
\end{Prop}
\begin{proof}
    The inclusion $\supseteq$ is \cref{lem:ideal_delta}. In order to prove the other inclusion, write $\cat S \coloneqq \hsupp(X)$ and denote the idempotent localization-colocalization cofibre sequence associated to the finite ideal $\loct{\chi_{G,k} \mid G \in \cat S}$ by $\Gamma_{\cat S} \to \id \to L_{\cat S}$. By construction, the object $L_{\cat S}X$ satisfies the following two properties:
        \begin{enumerate}
            \item $L_{\cat S}X$ is torsion;
            \item $\hsupp(L_{\cat S}X) \subseteq \cat S$,
        \end{enumerate}
    because both of these hold for the other two terms in the associated triangle. Suppose that $L_{\cat S}X$ is non-zero. By (a) there exists a non-zero torsion element $x \in H_n(L_{\cat S}X)(G)$ for some $n$, and by (b) we know that $G \in \cat S$. Up to replacing our element with its image under the structure maps, we can assume that $\alpha^* (x)=0$ for all $\alpha$ which are not isomorphisms; this uses that the family is linear. This element $x$ represents a map $e_G \to H_n(L_{\cat S}X)$ which factors through the canonical epimorphism $e_G \to \chi_{G,k[\Out(G)]}$. This yields a non-zero map $\chi_{G,k[\Out(G)]} \to H_n(L_{\cat S}X)$ in $\A{\cat{C}_p}$. \Cref{lem:pcyclic_homseq} then provides a lift to a non-zero map $\Sigma^n\chi_{G,k[\Out(G)]} \to L_{\cat S}X$, contradicting the fact that $L_{\cat S}X \in \loct{\chi_{G,k} \mid G \in \cat S}^{\perp}$. Therefore, $L_{\cat S}X = 0$ and $X \simeq \Gamma_{\cat S}X \in \loct{\chi_{G,k} \mid G \in \cat S}$, as desired.
\end{proof}

The above description gives us a complete classification of torsion localizing ideals for this family.
\begin{Cor}\label{cor-class-torsion-loc-p-cyclic}
    Homological support induces a bijection
        \[
            \hsupp\colon \Ideals^{\tors}(\D{\cat C_p}) \xrightarrow{\sim} 
                {\begin{Bmatrix}
                    \text{subsets of } \pi_0\cat C_p
                \end{Bmatrix}}.
        \]
\end{Cor}
\begin{proof}
    If $\cat L$ is a torsion ideal in $\D{\cat C_p}$, then 
        \[
            \cat L = \loct{\SET{\Char_{G,k}}{G\in\hsupp(\cat L)}}
        \]
   by taking a union over all objects in $\cat L$ and applying \cref{lem:torsionideal,prop:locX-torsion}. The resulting classification then follows.       
\end{proof}

We now turn to giving a classification of the localizing ideals in $\D{\cat{C}_p}$. In order to do so, we introduce the extended homological support.
\begin{Cons}
    The homological support of a localizing ideal in $\D{\cat C_p}$ is naturally a subset of $\pi_0 \cat C_p$. In fact, there is an \emph{extended homological support}
    \begin{equation}\label{eq-extended-sup}
    \hsupp^+\colon \Ideals(\D{\cat C_p}) \rightarrow 
                {\begin{Bmatrix}
                    \text{subsets of } \pi_0\cat C_p^+
                \end{Bmatrix}}.
    \end{equation}
    defined by
    \[
    \hsupp^+(\cat L)\coloneqq 
    \begin{cases}
        \hsupp(\cat L) & \cat L \text{ torsion}\\
        \hsupp(\cat L)\cup \{\infty\} & \cat L \text{ not torsion}.
    \end{cases}
    \]
    This construction is compatible with the extended homological support used in \cref{thm:cyclicp-spectrum}, using \cref{lem:torsionideal}. 
\end{Cons}
\begin{Thm}\label{thm:pcyclic_ideals}
     Extended homological support \eqref{eq-extended-sup} induces a bijection
        \[
            \hsupp^+\colon \Ideals(\D{\cat C_p}) \xrightarrow{\sim} 
                {\begin{Bmatrix}
                    \text{open subsets of } \pi_0\cat C_p^+
                \end{Bmatrix}}.
        \]
\end{Thm}
\begin{proof}
    A localizing ideal $\cat L$ in $\D{\cat C_p}$ is either torsion or not torsion.
    In the first case, $\cat L$ is completely determined by its homological support by \cref{cor-class-torsion-loc-p-cyclic} as there is a bijection 
        \[
           \hsupp \colon \Ideals^{\tors}(\D{\cat C_p})
                \xrightarrow{\sim} 
            {\begin{Bmatrix}
                \text{subsets of } \pi_0\cat C_p
            \end{Bmatrix}}.
        \]
        Note that the right hand side corresponds exactly to the open subsets of $\pi_0\cat C_p^+$ not containing $\infty$. 
    In the second case, $\cat L$ is again completely determined by its homological support by \cref{thm-linear-not-torsion}  as there is a bijection 
        \[
            \hsupp(-)\colon \Ideals^{\nt}(\D{\cat C_p}) \xrightarrow{\sim} 
                {\begin{Bmatrix}
                    \text{cofinite subsets of } \pi_0\cat C_p
                \end{Bmatrix}}.
        \]
      Note that $U\subseteq \pi_0\cat C_p$ is cofinite if and only if $U \cup \{\infty \}$ is open in $\pi_0\cat C_p^+$. Therefore, we can rewrite the above classification as 
         \[
            \hsupp(-)\cup\{\infty\}\colon \Ideals^{\nt}(\D{\cat C_p}) \xrightarrow{\sim} 
                {\begin{Bmatrix}
                    \text{open subsets of } \pi_0\cat C_p^+ \text{ containing }\infty
                \end{Bmatrix}}
        \]
         This gives the result. 
\end{proof}

\begin{Cor}\label{cor:pcyclic_finiteideals}
    In $\D{\cat C_p}$, every localizing ideal is finite. In particular, the telescope conjecture holds for $\D{\cat C_p}$.
\end{Cor}
\begin{proof}
    This follows from \cref{thm:pcyclic_ideals} combined with \cref{lem:pcyclic_charcompact}.
\end{proof}

\begin{Rem}
    Since $\Spc(\D{\cat C_p}^c)$ is not finite discrete (\cref{thm:cyclicp-spectrum}), the previous result shows that \cref{cor:all_finite_has_finite_discrete_spectrum} can fail when $\cat{T}$ is not rigidly-compactly generated.
\end{Rem}

We extend the ordering $\gg$ on $\pi_0\cat{C}_p$ to $\pi_0\cat{C}_p^+$ by declaring that $\infty$ is maximal.
\begin{Cor}\label{cor:pcyclic_osmashingideal}
    A localizing ideal $\cat L$ in $\D{\cat C_p}$ is $\otimes$-smashing if and only if its extended homological support $\hsupp^+(\cat L)$ is upwards closed.
\end{Cor}
\begin{proof}
    In light of \cref{cor:pcyclic_finiteideals}, it suffices to classify those localizing ideals $\cat L$ for which the $\cat L$-local objects form an ideal in $\D{\cat C_p}$. If the extended homological support of $\cat L$ is upwards closed and non-empty, then \cref{thm:pcyclic_ideals} implies that $\cat L = \loct{e_{C_{p^n}}}$ for some $n$, which is $\otimes$-smashing by \cref{lem:eS_osmashing}.

    In order to prove the converse, consider some $\otimes$-smashing ideal $\cat L$. By \cref{prop:osmashingideals_hsupp}, $\hsupp(\cat L)$ is upwards closed in $\pi_0\cat{C}_p$. Set $\cat V \coloneqq \hsupp^+(\cat L)$, which is open in $\pi_0\cat C_p^+$ by \cref{thm:pcyclic_ideals}. We distinguish two cases. Firstly, if $\hsupp(\cat L) = \emptyset$, then $\cat V = \emptyset$ as well by openness. On the other hand, if $\hsupp(\cat L) \neq \emptyset$, it remains to show that $\infty \in \cat V$. 
    
    Suppose that this is not the case. For brevity we write $\Char_{i,V}$ for $\Char_{C_{p^i},V}$. For any $X \in \D{\cat C_p}$ and any $i \geq 0$, there is a fibre sequence
        \[
            \Hom(\Char_{i,V},X) \to \Hom_{k[\Out(C_{p^i})]}(V,X(G_i))  \to \Hom_{k[\Out(C_{p^{i+1}})]}(V,X(G_{i+1}))
        \]
    obtained by applying $\Hom(-,X)$ to the short exact sequence \eqref{eq:cyclicp_chi}. Here, the second map is induced by the structure map of $X$. Applied to $X = \unit$, we deduce that
        \[
            \Hom(\Char_{i,V},\unit) = 0
        \]
    for all $i \geq 0$ and all $V$; in other words, $\unit$ is $\cat L$-local (using \cref{thm:pcyclic_ideals}). But $\Char_{i,k} \otimes \unit \simeq \Char_{i,k}$ is in $\cat L$ for $i \in \hsupp(\cat L)$, hence the $\cat L$-locals do not form an ideal, contradicting our assumption. Consequently, $\infty \in \cat V$ and the latter is upwards closed in $\pi_0\cat C_p^+$.
\end{proof}

\begin{Rem}\label{rem:smashingidempotents}
    To illustrate the behaviour of non-$\otimes$-smashing localizations, consider the ideal $\cat L = \loct{\Char_{C_{p^i}}\mid i \geq 0}$ with corresponding localization endofunctor $L \colon \D{\cat C_p} \to \D{\cat C_p}$. As computed in the proof of \cref{cor:pcyclic_osmashingideal}, the unit $\unit$ is $\cat L$-local, hence $L\unit \simeq \unit$. The endofunctor $-\otimes L\unit$ would thus identify with the identity functor, whereas $L$ itself sends every torsion object to zero.
    With a view towards defining a version of Balmer--Favi(--Sanders) support in the non-rigid setting, this suggests that it is better to work with $L$ as opposed to $-\otimes L\unit$ for finite localizations which are not $\otimes$-smashing.
\end{Rem}

\subsection{Elementary abelian $p$-groups}\label{ssec:pea}

Let us now discuss the case where $\cat U = \cat E_p$ is the family of elementary abelian $p$-groups.
\begin{Thm}\label{thm-thick-ideal-element}
    The spectrum $\Spc(\D{\cat E_p}^c)$ is homeomorphic to $\Spec(\Z)_{\inv}$, the inverse topology on $\Spec(\Z)$.
    Moreover, any thick ideal of $\D{\cat{E}_p}^c$ is radical, and the homological support induces an order-preserving bijection
    \[
    \hsupp\colon \tIdeals(\D{\cat E_p}^c) \xrightarrow{\sim} {\begin{Bmatrix}
                    \text{empty or cofinite subsets of } \pi_0\cat E_p
                \end{Bmatrix}}.
    \]
\end{Thm}
\begin{proof}
    This is a consequence of \cite[Theorem 6.13]{BBPSW2025bpp}.
\end{proof}
As a special case of \cref{thm-linear-not-torsion} we obtain the following classification of non-torsion localizing ideals. 
\begin{Thm}\label{thm:pea_ideals}
    Homological support induces a bijection
        \[
            \hsupp\colon \Ideals^{\nt}(\D{\cat E_p}) \xrightarrow{\sim} 
                {\begin{Bmatrix}
                    \text{cofinite subsets of } \pi_0\cat E_p
                \end{Bmatrix}}.
        \]
\end{Thm}

The classification of torsion localizing ideals in the elementary abelian case seems much harder than the cyclic case. One of the reasons is given by the following result:

\begin{Lem}\label{lem:pea_delta}
    The characteristic representation $\Char_{G,V} \in \D{\cat E_p}$ is not compact for any $G \in \cat E_p$ and non-zero representation $V$.
\end{Lem}
\begin{proof}
    Since the singletons are not cofinite in $\pi_0 \cat E_p$, \cref{thm-thick-ideal-element} implies that there is no compact object in $\D{\cat E_p}$ with singleton homological support.
\end{proof}

\begin{Rem}\label{rem:pea_torsion}
    Some research using LLM tools suggests that the equality 
    \[
    \D{\cat E_p}^{\tors} = \loct{\SET{\Char_{G,k}}{G\in\cat E_p}}
    \]
    does not hold, as opposed to the case of cyclic $p$-groups (\cref{cor-class-torsion-loc-p-cyclic}). This suggests that a classification of torsion ideals for elementary abelian $p$-groups analogous to  \cref{cor-class-torsion-loc-p-cyclic} might be too naive. We will return to this problem in future work.
\end{Rem}
    However, we can still classify finite, smashing, and $\otimes$-smashing ideals in $\D{\cat{E}_p}$.
\begin{Cor}\label{cor:pea_finiteideals}
A non-zero localizing ideal $\cat{L} \subseteq \D{\cat E_p}$ is finite if and only if it is non-torsion.
\end{Cor}
\begin{proof}
    If $\cat{L}$ is finite, then $\cat{L} = \loct{\cat{I}}$ for the thick ideal $\cat{I} = \cat{L} \cap \D{\cat E_p}^c$ by \cref{prop:idealNeemanThomason}. Since $\cat{L} \neq 0$, there is a non-zero $X \in \cat{I}$. As $X$ is compact, its homology has a non-torsion element by \cite[Theorem 7.8]{BBPSWstructural}, so $\cat{L}$ is non-torsion. Conversely, if $\cat{L}$ is non-torsion, then $\hsupp(\cat{L})$ is cofinite in $\pi_0\cat{E}_p$ by \cref{thm:pea_ideals}, and hence by \cref{thm-thick-ideal-element} there exists a thick ideal $\cat{I}$ of $\D{\cat{E}_p}^c$ with $\hsupp(\cat{I}) = \hsupp(\cat{L})$. Since this set is non-empty, $\cat{I}$ contains a non-zero compact object, so $\Loc\langle \cat{I}\rangle$ is non-torsion by \cite[Theorem 7.8]{BBPSWstructural}. As $\hsupp(\Loc\langle \cat{I}\rangle) = \hsupp(\cat{I}) = \hsupp(\cat{L})$, we get $\cat{L} = \Loc\langle \cat{I} \rangle$ by \cref{thm:pea_ideals}, so $\cat{L}$ is finite.
\end{proof}

\begin{Rem}\label{rem:pea_finite}
    If a non-zero localizing ideal $\cat{L} \subseteq \D{\cat{E}_p}$ is finite, then it has cofinite homological support. However, the converse fails: $\cat{L} = \loct{\SET{\Char_{G,k}}{G\in\cat E_p}}$ is a torsion ideal with $\hsupp(\cat{L}) = \pi_0\cat{E}_p$ which is cofinite.
\end{Rem}

\begin{Cor}\label{cor:pea_telescopeconj}
    The telescope conjecture holds for $\D{\cat E_p}$.
\end{Cor}
\begin{proof}
    If $\cat L$ is a non-zero smashing ideal in $\D{\cat E_p}$, then \cref{prop:torsionideal_smashing} shows that it cannot be torsion, hence \Cref{cor:pea_finiteideals} implies that $\cat L$ is finite.
\end{proof}
\begin{Cor}\label{cor:pea_smashingideals}
    Homological support induces an order-preserving bijection
    \[
    \hsupp\colon {\begin{Bmatrix}
                    \text{smashing ideals in } \D{\cat E_p}
                \end{Bmatrix}}\xrightarrow{\sim} {\begin{Bmatrix}
                    \text{empty or cofinite subsets of } \pi_0\cat E_p
                \end{Bmatrix}}.
    \]
\end{Cor}
\begin{proof}
    By \cref{prop:finiteidealssmashing} and \cref{cor:pea_telescopeconj}, the smashing ideals of $\D{\cat E_p}$ are precisely the finite ideals. By \cref{cor:finiteideals}, these are in order-preserving bijection with $\tIdeals(\D{\cat E_p}^c)$ via $\cat L \mapsto \cat L \cap \D{\cat E_p}^c$, with inverse $\cat I \mapsto \Loc\langle \cat I\rangle$. The claim now follows from \cref{thm-thick-ideal-element}.
\end{proof}
\begin{Rem}\label{rem:pea_smashing_vs_all}
We note that it is possible to have cofinite homological support, and not be smashing. Indeed, the torsion ideal $\loct{\SET{\Char_{G,k}}{G\in\cat E_p}}$ has support $\pi_0\cat E_p$, but cannot be smashing by \Cref{prop:torsionideal_smashing}. 
\end{Rem}
\begin{Cor}\label{cor:pea_osmashingideals}
    A non-zero localizing ideal $\cat L \subseteq \D{\cat E_p}$ is $\otimes$-smashing if and only if it is non-torsion and $\hsupp(\cat L)$ is upwards closed. In other words, the $\otimes$-smashing ideals of $\D{\cat E_p}$ are $\{0\}$ and $\loct{e_G}$ for $G \in \cat E_p$.
\end{Cor}
\begin{proof}
    Suppose that $\cat L$ is a non-zero $\otimes$-smashing ideal. Then it is smashing by \cref{lem:tensorsmashingideals}, hence finite by \Cref{cor:pea_telescopeconj}, and therefore non-torsion by \Cref{cor:pea_finiteideals}. Its homological support is upwards closed by \Cref{prop:osmashingideals_hsupp}.

    Conversely, suppose that $\cat L$ is non-torsion and that $\hsupp(\cat L)$ is upwards closed. Since $\cat L \neq 0$, its homological support is non-empty. Let $G \in \hsupp(\cat L)$ be of minimal rank. Since $(C_p)^m \gg (C_p)^n$ if and only if $m \geq n$, we get $\hsupp(\cat L) = \ua\{G\}$. The ideal $\loct{e_G}$ is non-torsion because $e_G$ is torsion-free (\cref{ex:eG-tf}), and $\hsupp(\loct{e_G}) = \ua\{G\}$ by \Cref{ex:hsupp_e_and_t}. Hence $\cat L = \loct{e_G}$ by \Cref{thm:pea_ideals}, which is $\otimes$-smashing by \Cref{lem:eS_osmashing}.
\end{proof}

\begin{Rem}
    The assumption that $\cat L$ is non-torsion is essential in \cref{cor:pea_osmashingideals}. The ideal $\cat{L} = \loct{\SET{\Char_{G,k}}{G\in\cat E_p}}$ of \cref{rem:pea_finite} is non-zero and torsion, and $\hsupp(\cat{L}) = \pi_0\cat{E}_p$ is upwards closed. However, $\cat L$ is not smashing by \cref{prop:torsionideal_smashing}, and in particular it is not $\otimes$-smashing.
\end{Rem}

Motivated by the above results, we finish this paper with the following question, which we plan to investigate in future work (see also \cite[Question 5.7]{PengXu}):

\begin{Que}
    For which families $\cat U$ of finite groups does $\D{\cat U}$ satisfy the telescope conjecture? 
\end{Que}

\bibliographystyle{alpha}
\bibliography{reference}

\end{document}